\documentclass[reqno]{amsart}

\usepackage{verbatim}
\usepackage[textsize=scriptsize]{todonotes}
\usepackage{tikz-cd}
\usepackage{etex}
\usepackage{hyperref}
\usepackage{cleveref}
\usepackage[T1]{fontenc}

\usepackage[all,cmtip]{xy}
\usepackage{multicol}

\hypersetup{
   colorlinks,
   linkcolor={red},
   citecolor={blue!50!black},
   urlcolor={blue!80!black}
}

\usepackage{chemarr}
\usepackage{amssymb}
\usepackage{amsmath}
\usepackage{comment}
\usepackage{spectralsequences}
\usepackage{cleveref}
\usepackage{mathtools}
\usepackage{rotating}
\usepackage{wrapfig}
\usepackage{outlines}
\usepackage{graphicx}
\usepackage{xcolor}
\usepackage{bbm}
\usepackage{enumitem}

\theoremstyle{definition}
\newtheorem{nul}{}[section]
\newtheorem{defn}[nul]{Definition}

\newtheorem{Cons}[nul]{Construction}

\newtheorem{Ex}[nul]{Example}

\newtheorem*{dfn*}{Definition}
\newtheorem*{axm*}{Axiom}
\newtheorem*{ntn*}{Notation}
\newtheorem*{exm*}{Example}
\newtheorem*{exr*}{Exercise}
\newtheorem*{int*}{Intuition}
\newtheorem*{qst*}{Question}
\newtheorem*{rmk*}{Remark}

\theoremstyle{plain}

\newtheorem{thm}[nul]{Theorem}
\newtheorem{prop}[nul]{Proposition}
\newtheorem{lem}[nul]{Lemma}

\newtheorem{cor}[nul]{Corollary}

\newtheorem*{thm*}{Theorem}
\newtheorem*{prop*}{Proposition}
\newtheorem*{cor*}{Corollary}
\newtheorem*{lem*}{Lemma}
\newtheorem*{cnj*}{Conjecture}

\let\oldwidetilde\widetilde
\protected\def\widetilde{\oldwidetilde}

\DeclareMathOperator{\Hom}{\mathrm{Hom}}

\DeclareMathOperator{\coker}{\mathrm{coker}}

\DeclareMathOperator{\FF}{\mathbb{F}_2}

\DeclareMathOperator{\A}{\mathcal{A}}

\DeclareMathOperator{\Ext}{\mathrm{Ext}}

\DeclareMathOperator{\Fun}{\text{Fun}}

\DeclareMathOperator{\Sp}{\mathrm{Sp}}

\DeclareMathOperator{\Sq}{\mathrm{Sq}}

\newcommand{\BO}{\mathrm{BO}}

\newcommand{\bracket}[1]{\left< #1 \right>}
\newcommand{\Thom}{\mathrm{Thom}}
\renewcommand{\S}{\mathbb S}
\newcommand{\R}{\mathbb R}
\newcommand{\pa}{\partial}
\newcommand{\Ani}{Ani}
\renewcommand{\bar}[1]{\overline{#1}}
\newcommand{\Tor}{\mathrm{Tor}}
\renewcommand{\Bar}{\mathrm{Bar}}
\newcommand{\coBar}{\mathrm{coBar}}
\newcommand{\MObar}{\overline{MO}}
\newcommand{\cyc}{\mathrm{cyc}}

\newcommand{\HF}{\mathrm{H}\FF}
\newcommand{\HFbar}{\overline{\HF}}

\usepackage{tikz}
\usetikzlibrary{matrix,arrows,decorations}
\usepackage{tikz-cd}

\usepackage{adjustbox}

\let\oldtocsection=\tocsection
 
\let\oldtocsubsection=\tocsubsection
 
\let\oldtocsubsubsection=\tocsubsubsection
 
\renewcommand{\tocsection}[2]{\hspace{0em}\oldtocsection{#1}{#2}}
\renewcommand{\tocsubsection}[2]{\hspace{1em}\oldtocsubsection{#1}{#2}}
\renewcommand{\tocsubsubsection}[2]{\hspace{2em}\oldtocsubsubsection{#1}{#2}}

\usepackage[margin=1.5in]{geometry}
\usepackage{etoolbox}
\newtoggle{draft}

\togglefalse{draft}

\iftoggle{draft} {
\newcommand{\NB}[1]{\todo[color=gray!40]{#1}}
\newcommand{\TODO}[1]{\todo[color=red]{#1}}
}{ 
\newcommand{\NB}[1]{}
\newcommand{\TODO}[1]{}
\renewcommand{\todo}[1]{}
\renewcommand{\todo}[1]{}
}

\usepackage{tikz}
\usetikzlibrary{tikzmark}
\usepackage{amssymb}
\usepackage{array}
\usepackage{rotating}

\title[Adams classes and characteristic numbers]{Adams Classes as Characteristic Numbers via the Pontrjagin--Thom Isomorphism}

\author{Yuxuan Li}
\address{Qiuzhen College, Tsinghua University}
\email{yxli22@mails.tsinghua.edu.cn}

\begin{document}

\begin{abstract}
    The Pontrjagin-Thom isomorphism identifies the stable homotopy groups of spheres with the cobordism groups of stably framed manifolds. The Adams spectral sequence is a powerful tool for computing the stable homotopy groups of spheres. This paper studies how the Adams spectral sequence can be interpreted geometrically on the cobordism side, following Laures \cite{Laures2000ONCO} and Lannes-Miller \cite{millernotes}.
	
    Building on the generalized Pontrjagin-Thom isomorphism for manifolds with corners, we give a cobordism-theoretic interpretation of the Adams tower and establish a general procedure that assigns a characteristic-number formula to each bar representative of a class in Tor over the Steenrod algebra. More precisely, for a framed manifold arising as the deepest corner of an $(O,\text{fr})^n$-manifold, the corresponding Adams $E_2$-class is evaluated by an explicit characteristic-number formula.
	
    As applications, we recover the characteristic-number formula for Kervaire invariant classes in Lannes-Miller \cite{millernotes} and compute formulas for the Adams 2-line classes $h_i h_j$ and for the Adams 3-line Burklund-Xu family $h_j^3$.
    
\end{abstract}

\maketitle

\setcounter{tocdepth}{1}
\tableofcontents
\vbadness 5000

\section{Introduction}
\label{sec:introduction}
The starting point of this paper is the Pontrjagin-Thom isomorphism \cite{pontryagin1976smooth,thom1954quelques}:
$$\pi_*\S \cong \{\text{stably framed manifold}\}/\text{cobordism}$$
Here the left-hand side is the stable homotopy groups of spheres, and the right-hand side is the cobordism group of stably framed manifolds.

Computing the stable homotopy groups of spheres is a central problem in stable homotopy theory. Among the various methods developed for this purpose, the Adams spectral sequence \cite{AdamsSseq} stands out as one of the most powerful tools.
\[ E_2^{s,t} \cong \Ext_{\A^*}^{s,t}(\FF,\FF) \Rightarrow \pi_{t-s}(\S_2^\wedge) \]

The $E_2$-page of the spectral sequence is the $\Ext$-group over the Steenrod algebra, which is purely algebraic and computable. The right-hand side is the $2$-completed stable homotopy groups of spheres, which is our goal.

Given the Adams spectral sequence, one may ask two questions:
\begin{itemize}
	\item For a certain class on the $E_\infty$-page, can we construct a framed manifold $M$ that represents some homotopy element detected by this class?
	\item Does an analogue of the Adams spectral sequence exist on the cobordism group side?
\end{itemize}

Historically, both questions have been addressed by many mathematicians.

The first problem has been solved in many cases.

The base cases are the elements $h_i\in \Ext^{1,2^i}_{\A^*}(\FF,\FF)$ that generate the Adams $1$-line; these are the Hopf invariant one elements. The elements $h_i$ survive for $i=0,1,2,3$. The remaining elements support nontrivial differentials, as shown in \cite{Adams}:
\[ d_2(h_j) = h_0 h_{j-1}^2, j\ge 4 \]
The elements $h_0,h_1,h_2,h_3$ detect the manifolds $S^0,S^1,S^3,S^7$ with real, complex, quaternionic, and octonionic framings \cite{pontryagin1976smooth}.

The Pontrjagin-Thom isomorphism is symmetric monoidal, so the product of those elements detects the Cartesian product of the corresponding framed manifolds.

We recall two useful constructions of framed manifolds.

The first method is the extended power construction, introduced by Jones \cite{Jones30} and summarized by Bruner \cite{bruner2001extended}. The idea is that, in homotopy theory, if one has two maps
\[ \S^{kn+m}\to (\S^{n})^{\otimes k}_{h\Sigma_k},\quad \S^n\to \S \]
using the ring structure of $\S$, one can form a composition
\[ \S^{kn+m}\to (\S^{n})^{\otimes k}_{h\Sigma_k}\to \S^{\otimes k}_{h\Sigma_k}\to \S \]
This can be translated into manifold terms: the map $\S^{kn+m}\to (\S^{n})^{\otimes k}_{h\Sigma_k}$ corresponds to a manifold $M^m$ with a principal $\Sigma_k$ bundle $\tilde M\to M$ satisfying certain conditions on its stable normal bundle, and the map $\S^n\to \S$ corresponds to a framed manifold $N^n$. The framed manifold corresponding to the composition can be constructed as
\[ \tilde M \times_{\Sigma_k} N^{\times k} \]
which is a twisted product of $M$ and $N^{\times k}$. 

Using this method, following the quartic operation sending $h_3$ to $h_4^2$, Jones constructed a framed manifold of Kervaire invariant one in dimension $30$ \cite{Jones30}. Bruner constructed framed manifolds detected by $h_1h_4$, $h_1h_5$, $h_0e_0$, $c_1$, etc., in \cite{bruner2001extended}.

The second method uses compact Lie groups. In \cite{Wood}, Wood shows that $SU(3)$ can be suitably framed to represent any element in $\pi_8\S$, and the exceptional Lie group $G_2$ can be suitably framed to represent the element $\kappa\in\pi_{14}\S$ detected by $d_0\in \Ext^{4,18}_{\A^*}(\FF,\FF)$.

In \cite{OSSA1982315}, Ossa studied the homotopy elements represented by compact Lie groups. One interesting result is:
\[ 72[G,\mathcal L]=0 \]
A compact Lie group of positive dimension with the left-invariant framing always produces a $72$-torsion element. In particular, he analyzed the semisimple Lie groups and found manifolds corresponding to $\nu,\bar\nu,\kappa,\eta\kappa,\eta\bar\kappa+\sigma^3$, etc.

In \cite{minami2025homotopy}, Minami considered quotients of compact Lie groups and showed that each element in $\pi_i\S$, for $0\le i\le 21$, can be represented by an explicitly constructed framed manifold.

For the second problem, in the paper \cite{Laures2000ONCO}, Laures established the Pontrjagin-Thom isomorphism (Theorem~\ref{Thm:PTgen}) for $\bracket{n}$-manifolds, and applied this theorem to analyze the Adams-Novikov spectral sequence. He found the characteristic number corresponding to the $3$-primary homotopy element $\beta$.

In the notes \cite{millernotes}, Lannes and Miller applied the generalized Pontrjagin-Thom isomorphism to study the Adams spectral sequence. They found that the elements $h_i$ and $h_i^2$ can be translated into characteristic numbers. In particular, they recovered Browder's theorem \cite{Browder1969Kervaire}, which says that a framed manifold is detected by some $h_i^2$ if and only if it has Kervaire invariant one.

In the paper \cite{Ozornova09}, Ozornova described the Thom reduction induced by $MU \to H\mathbb{F}_p$ in terms of Chern characteristic numbers of manifolds with corners. As applications, she recovered the facts that $[SU(3),L]$ is detected by $h_1h_3$ and $[U(3),L]$ is detected by $h_1^2h_3$ in the Adams spectral sequence at the prime $2$. She also identified $[Sp(2),L]$ with $\beta_1$ at the prime $3$.

The main goal of this paper is to generalize the framework developed by Laures, Lannes and Miller:

\begin{thm}[Main theorem, Theorem~\ref{Thm:Tor-Char}]
	Let $P^{n+m}$ be an $(O,\text{fr})^n$-manifold. Let $\sum [a_1|\cdots |a_n] \in \Bar^n(\FF,\FF)$ be a cycle, which corresponds to an element in $\Tor_{n,n+m}^{\A^*}(\FF,\FF)$, thus a map $\Ext^{n,n+m}_{\A^*}(\FF,\FF)\to \FF$. Then, the composition
	\[ \pi_{n+m}(\MObar)^{\otimes n}\to \Ext_{\A^*}^{0,n+m}(H^*\MObar^{\otimes n}, \FF) \to \Ext^{n,n+m}_{\A^*}(\FF,\FF)\to \FF \]
	sends the $(O,\text{fr})^n$-manifold $P$ to the characteristic number
    \[\langle \sum \rho_{a_1}( \rho_{a_2}( \cdots \rho_{a_{n-1}}( a_n U_n ) \cdots ) ), [P,\pa P]\rangle \in \FF.\]
\end{thm}

Here $(O,\text{fr})^n$-manifold is a certain kind of manifold with corners, with certain conditions on the tangent bundle, and $\sum \rho_{a_1}( \rho_{a_2}( \cdots \rho_{a_{n-1}}( a_n U_n ) \cdots ) )$ is a characteristic class defined for such manifolds. 

Using this theorem, we compute the characteristic number corresponding to the elements $h_ih_j$ and $h_j^3$. 

\begin{thm}[Characteristic number for general $h_i h_j$, Theorem~\ref{Thm:hihj}]
    Let $P^{2^i + 2^j}$ be an $(O,\text{fr})^2$-manifold, and $M$ be its corner. Then $M$ is detected by $h_i h_j$ (assume $i\le j-2 $) if and only if the following characteristic number is nontrivial:
	\[ \langle v_{2^i}(\nu_1)w_{2^j}(\nu_2) + v_{2^{i+1}}(\nu_1)w_{2^j-2^i}(\nu_2)+\sum_{k=0}^i v_{2^i+2^j-2^k}(\nu_1)w_{2^k}(\nu_2), [P,\pa P]\rangle \in \FF \]
\end{thm}

The survival pattern of the elements $h_ih_j$ is summarized in \cite{LWXKerv}. On the Adams $2$-line, the only surviving elements are:
\[ h_0h_2, h_0h_3, h_2h_4, h_1h_j (j\ge 3), h_j^2 (j\le 6) \]

From the Hopf invariant one differentials, the computation of the Adams $4$-line \cite{LinExt4}, and the Leibniz rule, the elements that survive to the $E_3$-page are:
\[ h_0h_2, h_0h_3, h_0h_4, h_2h_4, h_2h_5, h_3h_5, h_3h_6, h_1h_j (j\ge 3), h_j^2 (j\ge 0) \] 
	
May \cite{Maythesis} proved that $h_0h_2, h_0h_3, h_2h_4$ and $h_j^2$ for $j \le 3$ survive. Mahowald-Tangora \cite{MahowaldTangora} proved that $h_0h_4, h_2h_5$ support nonzero $d_3$-differential, $h_3h_5$ supports a nonzero $d_4$-differential, and $h_4^2$ survives. Isaksen-Wang-Xu \cite{IWX} proved that $h_3h_6$ supports a nonzero $d_3$-differential. Mahowald \cite{Mahowaldetaj} proved that $h_1h_j$ for $j \ge 3$ survive. Barratt-Jones-Mahowald \cite{BJMtheta5} proved that $h_5^2$ survives (see \cite{Xu, IWX} for alternative proofs). Hill-Hopkins-Ravenel \cite{HHR} proved that $h_j^2$ supports nonzero differentials for $j \ge 7$ (the targets of these differentials are still unknown). Lin-Wang-Xu \cite{LWXKerv} proved that $h_6^2$ is a permanent cycle.

If an element $h_ih_j$ does not survive to the $E_\infty$-page, it must support some nontrivial differentials. Therefore the corresponding characteristic number for $(O,\text{fr})^2$-manifold must vanish. Among the surviving elements, one particular case is the Mahowald $\eta_j$-family \cite{Mahowaldetaj}, $h_1h_j$, which survives for $j\ge 3$. A closed-form formula for the corresponding characteristic numbers can be written as follows:

\begin{cor}[Characteristic number for $h_1h_j$, Corollary~\ref{Thm:h1hj}]
	Let $P^{2^j + 2}$ be an $(O,\text{fr})^2$-manifold, and $M$ be its corner. Then $M$ is detected by $h_1 h_j$ ($j\ge 3$) if and only if the following characteristic number is nontrivial:
	\[ \langle v_2(\nu_1)w_{2^j}(\nu_2) + v_4(\nu_1)w_{2^j-2}(\nu_2) + v_{2^j+1}(\nu_1)w_1(\nu_2) + v_{2^j}(\nu_1)w_2(\nu_2), [P,\pa P]\rangle \in \FF \]
\end{cor}

A potential future direction is to construct  explicit framed manifolds detected by elements $h_1 h_j$.

For the case $h_j^3$, the result is as follows:

\begin{thm}[Characteristic number for $h_j^3$, Theorem~\ref{Thm:hj3}]
	Let $P^{3\cdot 2^j}$ be an $(O,\text{fr})^3$-manifold, and $M$ be its corner, which is a framed manifold of dimension $3\cdot 2^j - 3$. There is an explicitly defined characteristic class
	\[ \mathcal C^{(3)}_j\in H^{3\cdot 2^j}(P,\partial P;\mathbb F_2), \]
	given in Theorem~\ref{Thm:hj3}, such that $M$ is detected by $h_j^3$ if and only if the following characteristic number is nontrivial:
	\[ \langle\mathcal C^{(3)}_j(P), [P,\pa P]\rangle \in \FF \]
\end{thm}

As shown by Burklund-Xu \cite{BXhj3} for $j\ge 6$ and Isaksen-Wang-Xu \cite{IWX} for $j=5$, we have the following differential:
\[ d_4(h_j^3) = h_0^3g_{j-2} \neq 0 , j\ge 5\]

So the elements $h_j^3$ survive only for $j\le 4$.

Therefore, the characteristic numbers corresponding to $h_j^3$ for $j\ge 5$ always vanish. This is proved by purely homotopy-theoretic methods, but may admit interesting geometric interpretations, as in the Kervaire invariant case.

\par\medskip
\noindent\textbf{Organization of the paper.} Section $2$ reviews the Adams spectral sequence and the generalized Pontrjagin-Thom isomorphism. Section $3$ develops a framework for translating Adams classes into characteristic numbers and applies it to explicit examples.

\par\medskip
\noindent\textbf{Acknowledgments.} The author would like to thank Zhouli Xu for suggesting this project, and to thank Haynes Miller, Gerd Laures, and Shangjie Zhang for conversations. The author also acknowledges the assistance of ChatGPT in finding the explicit bar representative in Construction~\ref{cons:magic}. It was additionally used to refine the exposition in the appendix and to polish the English. The author takes full responsibility for all content produced with the assistance of AI.

\section{Basic Settings}
\label{sec:settings}

\subsection{Adams Spectral Sequence}

We first introduce the Steenrod algebra $\A^*$ \cite{steenrod1962cohomology}. It is defined as the homotopy group of the mapping spectrum $\Hom(\HF,\HF)$:
\[ \A^* := \pi_{-*}\Hom(\HF,\HF). \]

As computed by Adem \cite{adem1952iteration}, the Steenrod algebra is generated by Steenrod operations $\Sq^i$ for $i\ge 0$ with $\Sq^0=1$, under the Adem relation
\[ \Sq^i\Sq^j = \sum_{k=0}^{\lfloor i/2 \rfloor} \binom{j-k-1}{i-2k} \Sq^{i+j-k}\Sq^k, 0<i<2j. \]

The Steenrod algebra admits the structure of a co-commutative Hopf algebra. Its dual, the dual Steenrod algebra $\A_*$ admits a clear description \cite{milnor1958steenrod}:
\[ \A_*\cong \FF[\xi_1,\xi_2,\dots] \]
The element $\xi_i$ has degree $2^i-1$. The comultiplication map (dual to the multiplication map of $\A^*$) can be described as:
\[ \Delta:\A_*\to \A_*\otimes \A_* \]
\[ \Delta (\xi_k) = \sum_{i=0}^k \xi_{k-i}^{2^i}\otimes \xi_i \]

Let $X$ be a bounded-below spectrum with degreewise finite-dimensional mod-$2$ homology. The cohomology of $X$ admits a left Steenrod action
\[ \A^*\otimes H^*X\to H^*X \]

Thus $H^*X$ admits a left $\A^*$-module structure, and $H_*X$ admits a left $\A_*$-comodule structure. Therefore we can define the $\Ext$-group
\[ \Ext^{s,t}_{\A^*}(H^*X,\FF) \cong \Ext^{s,t}_{\A_*}(\FF, H_*X). \]

Here the first $\Ext$ is taken in the category of left $\A^*$-modules, and the second $\Ext$ is taken in the category of left $\A_*$-comodules. The index $s$ is the cohomological degree, and $t$ is the internal degree. 

The $\Ext$-group can be computed using the cobar complex:
\begin{Cons}[cobar complex]
	The cobar complex of $X$ is the following complex of graded abelian groups:
	\[ H_*X\to \bar\A_*\otimes H_*X \to \bar\A_*\otimes\bar\A_*\otimes H_*X \to \cdots \]
	where the differentials are:
	\[ \bar\A_*^{\otimes n}\otimes H_*X \to \bar\A_*^{\otimes n+1}\otimes H_*X \]
	\begin{align*}
		[\gamma_1|\cdots|\gamma_n]\otimes x &\mapsto \sum [\gamma_1|\cdots|\gamma_n|\gamma']\otimes x' + \sum_{i=1}^n [\gamma_1|\cdots|\gamma_{i-1}|\bar\Delta(\gamma_i)|\gamma_{i+1}|\cdots|\gamma_n]\otimes x
	\end{align*}
\end{Cons}

Now we introduce the Adams spectral sequence for $X$:
\[ E_2^{s,t} \cong \Ext_{\A^*}^{s,t}(H^*(X),\FF) \Rightarrow \pi_{t-s}(X_2^\wedge) \]
\[ d_r:E_r^{s,t} \to E_r^{s+r, t+r-1} \]

We give a concrete construction of the Adams spectral sequence here, following \cite{adams1974stable}:
\begin{Cons}
	Consider the following tower:
	\[\begin{tikzcd}
		\vdots & \vdots \\
		{({\Sigma^{-1}\HFbar})^{\otimes 3}\otimes X} & {\HF\otimes {(\Sigma^{-1}\HFbar})^{\otimes 3}\otimes X} \\
		{({\Sigma^{-1}\HFbar})^{\otimes 2}\otimes X} & {\HF\otimes {(\Sigma^{-1}\HFbar})^{\otimes 2}\otimes X} \\
		{\Sigma^{-1}\HFbar\otimes X} & {\HF\otimes \Sigma^{-1}\HFbar\otimes X} \\
		X & {\HF\otimes X}
		\arrow[from=1-1, to=2-1]
		\arrow[from=2-1, to=2-2]
		\arrow[from=2-1, to=3-1]
		\arrow[from=3-1, to=3-2]
		\arrow[from=3-1, to=4-1]
		\arrow[from=4-1, to=4-2]
		\arrow[from=4-1, to=5-1]
		\arrow[from=5-1, to=5-2]
	\end{tikzcd}\]

	where $\HFbar$ is the cofiber of the unit map $\S\to \HF$, the horizontal maps are the unit maps, and the vertical maps 
	$$({\Sigma^{-1}\HFbar})^{i+1}\otimes X\to ({\Sigma^{-1}\HFbar})^{\otimes i}\otimes X $$
	are the fiber of the maps 
	$$({\Sigma^{-1}\HFbar})^{\otimes i}\otimes X \to \HF\otimes ({\Sigma^{-1}\HFbar})^{\otimes i}\otimes X $$
	
	Consider the associated spectral sequence of this tower; it converges to $\pi_{t-s}(X_2^\wedge)$, and the $E_1$-page is 
	\[ E_1^{s,t} \cong \pi_{t-s}(\HF\otimes (\Sigma^{-1}\HFbar)^{\otimes s}\otimes X) = \pi_{t}(\HF\otimes \HFbar^{\otimes s}\otimes X) = \bar \A_*^{\otimes s}\otimes H_*X \]
	
	where $\bar \A_*:= \coker(\FF\to \A_*)$ denotes the coaugmentation coideal of the dual Steenrod algebra. A careful check shows that the $d_1$-differential is exactly the cobar differential. Thus $(E_1,d_1)$ is isomorphic to the cobar complex of $X$, hence the $E_2$-page is the cohomology of the cobar complex,  $\Ext_{\A^*}^{s,t}(H^*X,\FF)$. 
\end{Cons}

Dually to the way the $\Ext$ group is computed by the cobar complex, the $\Tor$ group is computed by the bar complex. More precisely:

\begin{Cons}[Bar complex]
	The bar complex of $X$ is the following complex of graded $\FF$-vector spaces:
	\[ \cdots\to \bar\A^{*,\otimes 2}\otimes H^*X \to \bar\A^*\otimes H^*X\to H^*X \]
	where the differentials are :
	\[ \bar\A^{*,\otimes n+1}\otimes H^*X \to \bar\A^{*,\otimes n}\otimes H^*X \]
	\[ [a_1|\cdots|a_{n+1}]x\mapsto \sum_{i=1}^n [a_1|\cdots |a_{i-1}|a_ia_{i+1}|a_{i+2}|\cdots|a_{n+1}] x + [a_1|\cdots|a_n] a_{n+1}x \]
	The homology of the complex above is $\Tor^{\A^*}(H^*X,\FF)$.
\end{Cons}

There is a perfect pairing 
\[ (\bar\A_*^{\otimes n}\otimes H_*X)\otimes (\bar\A^{*,\otimes n}\otimes H^*X)\to \FF \]
therefore the $\Tor$ group is dual to the $\Ext$ group,
\[ \Ext_{\A_*}(\FF, H_*X) \cong \Tor^{\A^*}(H^*X,\FF)^*. \]
In particular, we have
\[ \Ext_{\A_*}(\FF,\FF) \cong \Tor^{\A^*}(\FF,\FF)^*. \]

\subsection{Pontrjagin-Thom isomorphism}
\subsubsection{The Classic Version}

Let us first recall the original version of the Pontrjagin-Thom isomorphism. Let $B$ be a topological space, and $f:B \to BO$ be a map, where $BO$ is the classifying space of the infinite orthogonal group.

\begin{defn}[manifold with $(B,f)$-structure]
	Given a smooth manifold $M^n$, a $(B,f)$-structure on its stable normal bundle is a lift $p:M \to B$ and a homotopy $f\circ p\simeq \nu_M$:
	\[\begin{tikzcd}
		& B \\
		M & BO
		\arrow["f", from=1-2, to=2-2]
		\arrow["p", dashed, from=2-1, to=1-2]
		\arrow["{\nu_M}"', from=2-1, to=2-2]
	\end{tikzcd}\]
	where $\nu_M$ is the map that classifies the stable normal bundle of $M$.
\end{defn}

\begin{defn}
	Let $M_1^n, M_2^n$ be manifolds with $(B,f)$-structure. A cobordism from $M_1$ to $M_2$ is a manifold with boundary $N^{n+1}$ with a $(B,f)$-structure, such that $\pa N$ and $M_1\coprod (-M_2)$ are diffeomorphic as manifolds with $(B,f)$-structure. Here $-M_2$ is $M_2$ with the opposite $(B,f)$-structure.
\end{defn}

\begin{thm}[Pontrjagin-Thom isomorphism,\cite{Stong}]\label{Thm:PT}
	There is an isomorphism
	\[ \pi_n\Thom(B,f) \cong \{n\text{-manifold with } (B,f)\text{-structure} \}/\text{cobordism} \]
\end{thm}

\begin{Ex}
	Take $B$ to be a single point and $f:B \to \BO$ to be the base-point. Then a $(B,f)$-structure is a fixed trivialization of the stable normal bundle, and the corresponding Thom spectrum is the sphere spectrum $\S$. Thus the Pontrjagin-Thom isomorphism yields:
	\[ \pi_n(\S) \cong \{\text{framed } n\text{-manifold}\}/\text{cobordism} \]
	
	If we take $B = \BO$, and $f$ to be the identity map, then any manifold admits a unique $(B,f)$-structure, and the corresponding Thom spectrum is the spectrum of unoriented cobordism, $MO$. Thus the isomorphism yields:
	\[ \pi_n(MO) \cong \{ n\text{-manifold}\}/\text{cobordism} \]
\end{Ex}

\begin{Ex}
	Take $B = \BO\times\BO$ and $f:B\to \BO$ to be the multiplication map. Then a $(B,f)$-structure is a splitting of the stable normal bundle $\nu \cong \nu_1 \oplus \nu_2$. Since the Thom spectrum functor is symmetric monoidal, $\Thom(B,f)\cong MO\otimes MO$. Thus the isomorphism yields:
	\[ \pi_n(MO\otimes MO) \cong \{ n\text{-manifold } M \text{ and a splitting } t:\nu_M\cong \nu_1\oplus \nu_2\}/\text{cobordism} \]
	
	The two unit maps $MO \rightrightarrows MO\otimes MO$ give two maps
	$$
	\left\{ 
	\begin{array}{l} 
		M^{n}\text{ mfd } 
	\end{array} 
	\right\} /\text{cob.}
	\longmapsto 
	\left\{ 
	\begin{array}{l} 
		N^{n}\text{ mfd, } \nu_N\simeq \nu_1\oplus \nu_2
	\end{array} 
	\right\} /\text{cob.}
	$$
	
	The left unit map sends
	\[ M\mapsto (M, \nu_M\simeq \nu_M\oplus 0) \]
	and the right unit map sends
	\[ M\mapsto (M, \nu_M\simeq 0\oplus \nu_M) \]
\end{Ex}

\subsubsection{The Generalized Version}

In the paper \cite{Laures2000ONCO}, Laures generalized the Pontrjagin-Thom isomorphism to a certain kind of manifold with corners, called $\bracket{n}$-manifolds. Let us recall the definition:

\begin{defn}[manifold with corners]
	A manifold with corners is a space $X$ covered by charts
	\[ \phi:\Omega\to \R^n_+ = [0,+\infty)^n \]
	which are homeomorphisms from open sets $\Omega$ to open sets of $\R^n_+$, and the transition maps should be diffeomorphisms.
\end{defn}

For $x\in \Omega$, the number of zeros $c(x)$ in $\phi(x)$ is independent of the choice of $\Omega$ and $\phi$. We define a connected face to be the closure of a connected component of $\{ x|c(x)=1 \}$. 

\begin{defn}[manifold with faces]
	A manifold with corners $X$ is a manifold with faces if each $x$ belongs to $c(x)$ different connected faces.
\end{defn}

\begin{defn}[$\bracket{n}$-manifold]
	A $\bracket{n}$-manifold is a manifold with faces $X$ together with an $n$-tuple $(\pa_1X,\dots,\pa_nX)$ of faces, so that:
	\begin{itemize}
		\item $\pa_1X \cup \cdots \cup \pa_{n}X = \pa X$
		\item $\pa_i X\cap\pa_jX$ is a face of $\pa_i X$ and of $\pa_j X$, for $i\neq j$.
	\end{itemize}
\end{defn}

Let $[1]$ be the category $\{0\to 1\}$, then a $\bracket{n}$-manifold X gives rise to a diagram $[1]^n\to \Ani$. For $a = (a_1,a_2,\dots,a_n) \in [1]^n$, we define $X(a)$ to be:
\begin{itemize}
	\item $X(a) = \bigcap_{i, a_i=0} \pa_iX$, if $a\neq (1,1\dots,1)$
	\item $X(1,1,\dots,1) = X$
\end{itemize} 

Therefore, for each $a\in [1]^n$, $X(a)$ carries a structure of $\bracket{k}$-manifold where $k = \sum a_i$, since
\[ \pa X(a) = \bigcup_{b<a} X(b). \]

\begin{Ex}
	The product of a $\bracket{n}$-manifold and a $\bracket{m}$-manifold is a $\bracket{n+m}$-manifold. The corresponding functor is
	\[ X\times Y: [1]^{n+m} = [1]^n\times [1]^m \to \Ani\times\Ani \to \Ani \]
\end{Ex}

\begin{Ex}
	A $\bracket{0}$-manifold is just a manifold (without boundary).
	
	A $\bracket{1}$-manifold is a manifold with boundary $M$, and the corresponding functor $[1]\to \Ani$ is $\pa M \to M$. 
	
	A $\bracket{2}$-manifold consists of the following: a manifold $M$, two manifolds with boundary $N_1,N_2$, so that $\pa N_1 = \pa N_2 = M$, and a manifold with boundary $P$, so that $\pa P = N_1\cup_M N_2$. The corresponding functor $[1]^2 \to \Ani$ is 
	\[\begin{tikzcd}
		{N_2} & P \\
		M & {N_1}
		\arrow[from=1-1, to=1-2]
		\arrow[from=2-1, to=1-1]
		\arrow[from=2-1, to=2-2]
		\arrow[from=2-2, to=1-2]
	\end{tikzcd}\]
\end{Ex}

\begin{defn}[cobordism of $\bracket{n}$-manifold]
	Two $\bracket{n}$-manifolds $P_1,P_2$ are cobordant if there exists a $\bracket{n+1}$-manifold $Q$ such that the last face of $Q$ is diffeomorphic to $P_1\coprod P_2$ as $\bracket{n}$-manifolds.
\end{defn}

For a manifold with boundary $M$, there is a canonical identification $TM|_{\pa M}\cong T\pa M \oplus \underline{\R}$. Therefore, there is a canonical equivalence between their stable normal bundles. More generally, let $X$ be a $\bracket{n}$-manifold; then the classifying maps of the stable normal bundles of the $X(a)$ assemble to form a morphism $\nu:X\to \underline{\BO}$ in the category $\Fun([1]^n, \Ani)$. Here $\underline{\BO}$ is the constant functor taking the value $\BO$.

Let $B$ be a functor $[1]^n\to \Ani$, and $f$ be a map $B \to \underline{\BO}$ in $\Fun([1]^n, \Ani)$. As the notation indicates, $B,f$ play the same role in the generalized Pontrjagin-Thom isomorphism.

\begin{defn}[$(B,f)$-structure on $\bracket{n}$-manifold]
	A $(B,f)$-structure on a $\bracket{n}$-manifold $X$ is a lift
	\[\begin{tikzcd}
		& B \\
		X & {\underline{BO}}
		\arrow["f"', from=1-2, to=2-2]
		\arrow["p", dashed, from=2-1, to=1-2]
		\arrow["{\nu_X}", from=2-1, to=2-2]
	\end{tikzcd}\]
\end{defn}

Define $\pi:[1]^{n+1}\to [1]^n$ to be the projection collapsing the last factor, then $\pi^*B$ is a functor $[1]^{n+1}\to \Ani$, and $\pi^*f$ is a natural transformation $\pi^*B\to \underline{BO}$. The last face of a $\bracket{n+1}$-manifold with $(\pi^*B,\pi^*f)$-structure is a $\bracket{n}$-manifold with a $(B,f)$-structure.

\begin{defn}[cobordism of $\bracket{n}$-manifold with $(B,f)$-structure]
	Two $\bracket{n}$-manifolds with $(B,f)$-structure, $P_1,P_2$, are cobordant if there exists a $\bracket{n+1}$-manifold $Q$ with $(\pi^*B,\pi^*f)$-structure such that the last face of $Q$, $\pa_{n+1}Q$, is diffeomorphic to $P_1\coprod (-P_2)$ as $\bracket{n}$-manifolds with $(B,f)$-structures.
\end{defn}

\begin{thm}[generalized Pontrjagin-Thom isomorphism]\label{Thm:PTgen}
	There is an isomorphism
	\[ \pi_m cof\Thom(B,f)\cong \{m\text{-dimensional }\bracket{n}\text{-manifold with } (B,f) \text{-structure} \}/\text{cobordism} \]
	Here $Thom(B,f)$ is a functor $[1]^n\to \Sp$, and $cof\ Thom(B,f)$ is its total cofiber.
\end{thm}

\begin{Ex}\label{Ex:PTMObar}
	Take $B$ to be $pt \to BO$, and $f:B\to \underline{BO}$ to be the natural map. A $\bracket{1}$-manifold with a $(B,f)$-structure is a manifold with boundary $N, \pa N = M$, together with a lift:
    \[\begin{tikzcd}
    	M && N & \\
    	& pt && BO \\
    	BO && BO
    	\arrow[hook, from=1-1, to=1-3]
    	\arrow[dashed, from=1-1, to=2-2]
    	\arrow["\nu"{pos=0.7}, from=1-1, to=3-1]
    	\arrow[dashed, from=1-3, to=2-4]
    	\arrow["\nu"{pos=0.7}, from=1-3, to=3-3]
    	\arrow[from=2-2, to=2-4]
    	\arrow[from=2-2, to=3-1]
    	\arrow[from=2-4, to=3-3]
    	\arrow[from=3-1, to=3-3]
    \end{tikzcd}\]
	Such a lift is equivalent to an equivalence $\nu_M\simeq 0$.
	
	The Thom spectra $\Thom(B,f)$ is isomorphic to $\S\to MO$, and the total cofiber is simply the cofiber of this map, denoted by $\overline{MO}$. The generalized Pontrjagin-Thom isomorphism yields:
	\[ \pi_n(\overline{MO}) \cong \{ (M^{n-1}=\pa N^n,t:\nu_M\simeq 0) \}/\text{cobordism} \]
	
	The natural map $MO\to \MObar$ induces map on cobordism groups
	$$
	\left\{ 
	\begin{array}{l} 
		M^{n}\text{ mfd } 
	\end{array} 
	\right\} /\text{cob.}
	\longmapsto 
	\left\{ 
	\begin{array}{l} 
		Q^{n}\text{ mfd with boundary } P^{n-1}, \nu_P\simeq 0
	\end{array} 
	\right\} /\text{cob.}
	$$
	which sends $M$ to $(Q:= M, P:=\emptyset)$.
	
	The natural map $\MObar\to \Sigma \S$ induces map on cobordism groups
	$$
	\left\{ 
	\begin{array}{l} 
		Q^{n}\text{ mfd. with boundary } P^{n-1}, \nu_P\simeq 0 
	\end{array} 
	\right\} /\text{cob.}
	\longmapsto 
	\left\{ 
	\begin{array}{l} 
		N^{n-1}\text{ mfd, } \nu_M\simeq 0
	\end{array} 
	\right\} /\text{cob.}
	$$
	which sends $(\pa Q=P, t:\nu_P\simeq 0)$ to $(P,t:\nu_P\simeq 0)$.
\end{Ex}

\section{Adams Classes as Characteristic Numbers}
\label{sec:application}
\subsection{General Framework}

Let us put the Adams spectral sequence and the Pontrjagin-Thom isomorphism together. Since $MO$ is an $\mathbb E_2$-$\HF$-algebra and $\HF$ is a field, $MO$ splits as a direct sum of shifted $\HF$'s. Therefore, the $MO$-based Adams spectral sequence is isomorphic to the $\HF$-based Adams spectral sequence from the $E_2$-page.

\begin{thm}
	Each spectrum and map appearing in the Adams tower admits a cobordism-theoretic interpretation.
\end{thm}

\begin{proof}
	Recall the Adams tower:
	\[\begin{tikzcd}
		\vdots & \vdots \\
		{(\Sigma^{-1}\MObar)^{\otimes 3}} & {MO\otimes (\Sigma^{-1}\MObar)^{\otimes 3}} \\
		{(\Sigma^{-1}\MObar)^{\otimes 2}} & {MO\otimes (\Sigma^{-1}\MObar)^{\otimes 2}} \\
		{\Sigma^{-1}\MObar} & {MO\otimes \Sigma^{-1}\MObar} \\
		\S & MO
		\arrow[from=1-1, to=2-1]
		\arrow[from=2-1, to=2-2]
		\arrow[from=2-1, to=3-1]
		\arrow[from=3-1, to=3-2]
		\arrow[from=3-1, to=4-1]
		\arrow[from=4-1, to=4-2]
		\arrow[from=4-1, to=5-1]
		\arrow[from=5-1, to=5-2]
	\end{tikzcd}\]

	Let us start from those $(\Sigma^{-1}\MObar)^{\otimes n}$. Recall Example~\ref{Ex:PTMObar}. If we take $B$ to be
	$$ (pt\to BO)^n:[1]^n\to \Ani_{/BO} $$
	Then the total fiber of the Thom spectra is $(\Sigma^{-1}\MObar)^{\otimes n}$. Therefore,
	$$
	\pi_k((\Sigma^{-1}\MObar)^{\otimes n}) \simeq 
	\left\{ 
	\begin{array}{l} 
		\langle n \rangle\text{-manifold } P^{n+k} \text{ with faces } N_1 \sim N_n \\ 
		\text{together with } \nu_P \simeq \nu_1 \oplus \dots \oplus \nu_n \text{ and } t_i:\nu_i\big|_{N_i} \simeq 0.
	\end{array} 
	\right\} \Bigg/ \text{cob.}
	$$
	$\bracket{n}$-manifold with additional structures as above is also called an $(O,\text{fr})^n$-manifold in \cite{millernotes}. 
	The vertical maps are $(\Sigma^{-1}\MObar)^{\otimes n+1} = \Sigma^{-1}\MObar\otimes (\Sigma^{-1}\MObar)^{\otimes n}\to (\Sigma^{-1}\MObar)^{\otimes n}$, which admit the following geometric description:
    \[
    \begin{gathered}
        \left\{
            \begin{array}{@{}l@{}}
                P^{n+k+1} \text{ with faces } N_1, \ldots, N_{n+1}, \\[2pt]
                \nu_P = \nu_1 \oplus \cdots \oplus \nu_{n+1},
                \quad t_i \colon \nu_i\big|_{N_i} \simeq 0
            \end{array}
        \right\}
        \\[4pt]
        \rotatebox[origin=c]{-90}{$\longmapsto$}
        \\[4pt]
        \left\{
            \begin{array}{@{}l@{}}
                N_1^{n+k} \text{ with faces }
                N_1 \cap N_2, \ldots, N_1 \cap N_{n+1}, \\[2pt]
                \nu_{N_1} = \nu_2 \oplus \cdots \oplus \nu_{n+1},
                \quad t_i \colon \nu_i\big|_{N_1 \cap N_i} \simeq 0
            \end{array}
        \right\}
    \end{gathered}
    \]
    
	In particular, $(\Sigma^{-1}\MObar)^{\otimes n}\to \S$ sends an $(O,\text{fr})^n$-manifold $P^{n+k}$ to its deepest corner $N_1\cap \cdots \cap N_n$, which is a framed manifold.
	
	Then consider $MO\otimes (\Sigma^{-1}\MObar)^{\otimes n}$. Take $B$ to be 
	$$ BO\times (pt\to BO)^n:[1]^n\to \Ani_{/BO} $$
	Then the total fiber of the Thom spectra is $MO\otimes (\Sigma^{-1}\MObar)^{\otimes n}$. Therefore,
	$$
	\pi_k(MO\otimes (\Sigma^{-1}\MObar)^{\otimes n}) \simeq 
	\left\{ 
	\begin{array}{l} 
		\langle n \rangle\text{-manifold } P^{n+k} \text{ with faces } N_1 \sim N_n \\ 
		\text{together with } \nu_P \simeq \nu_0 \oplus \nu_1\oplus \dots \oplus \nu_n \\ \text{ and trivializations }t_i:\nu_i\big|_{N_i} \simeq 0, 1\le i\le n.
	\end{array} 
	\right\} \Bigg/ \text{cob.}
	$$
	Notice that there is a new term $\nu_0$ in the splitting. $(\Sigma^{-1}\MObar)^{\otimes n}\to MO\otimes (\Sigma^{-1}\MObar)^{\otimes n}$ induces a map on homotopy groups, which is simply taking $\nu_0$ to be $0$, in our cobordism-theoretical interpretation.
	
	The $d_1$-differential may also be interpreted as:
	$$ MO\otimes (\Sigma^{-1}\MObar)^{\otimes n}\to \Sigma(\Sigma^{-1}\MObar)^{\otimes n+1} \to \Sigma MO\otimes (\Sigma^{-1}\MObar)^{\otimes n+1} $$
    \[
    \begin{gathered}
        \left\{
            \begin{array}{@{}l@{}}
                P^{n+k} \text{ with faces } N_1, \ldots, N_n, \\[2pt]
                \nu_P = \nu_0 \oplus \nu_1 \oplus \cdots \oplus \nu_n,
                \quad \nu_i\big|_{N_i} \simeq 0,\quad 1 \le i \le n
            \end{array}
        \right\}
        \\[4pt]
        \rotatebox[origin=c]{-90}{$\longmapsto$}
        \\[4pt]
        \left\{
            \begin{array}{@{}l@{}}
                P^{n+k} \text{ with faces } N_0, N_1, \ldots, N_n,
                \text{ where } N_0 = \emptyset, \\[2pt]
                \nu_P = 0 \oplus \nu_0 \oplus \nu_1 \oplus \cdots \oplus \nu_n,
                \quad \nu_i\big|_{N_i} \simeq 0,\quad 0 \le i \le n
            \end{array}
        \right\}
    \end{gathered}
    \]
\end{proof}

\begin{Ex}
	The maps $\pi_i\S\to \pi_i MO$ are trivial for degrees $i>0$, therefore those elements in $\pi_i\S$ admit a lift to $\pi_*\Sigma^{-1}\MObar$. This story has a geometric analogue: a framed manifold $M$ has a stably trivial tangent bundle and thus all Stiefel-Whitney numbers vanish. By Thom's theorem \cite{thom1954quelques}, $M$ must be the boundary of some manifold $N$. Then $M = \pa N$ with $\nu_M\simeq 0$ produces an element in $\pi_*(\Sigma^{-1}\MObar)$.
	
	Notice that the manifold $N$ is not constructed canonically, and therefore the lift is not canonical. In homotopy groups, the lift is also non-canonical. 
\end{Ex}

We can form the following composition:
\[ \pi_{m+n}\MObar^{\otimes n} \to \Ext_{\A^*}^{0,n+m}(H^*\MObar^{\otimes n}, \FF)\to \cdots\to \Ext_{\A^*}^{n,n+m}(\FF,\FF)\to\FF \]



Here the first map is the detecting map, and the second map is the composition of connecting homomorphisms of the $\Ext$ groups, and the third map is not yet specified.

Given a $\bracket{n}$-manifold $P$ that corresponds to an element in $\pi_m (\Sigma^{-1}\MObar)^{\otimes n}$, the goal is to identify the corresponding element in $\Ext_{\A^*}^{n,n+m}(\FF,\FF)$. This is equivalent to identifying its image in $\FF$ under each map $\Ext^{n,n+m}_{\A^*}(\FF,\FF)\to\FF$. 

The difficulty is to analyze the map $\Ext^{0,n+m}_{\A^*}(H^*\MObar^{\otimes n}, \FF)\to \FF$, which is the composition of connecting maps and the undetermined map $\Ext^{n,n+m}_{\A^*}(\FF,\FF)\to \FF$. Since $\Ext$ is dual to $\Tor$, the question becomes: compute the map 
$$\Tor_{n,n+m}^{\A^*}(\FF,\FF)\to \Tor_{n-1,n+m}^{\A^*}(H^*\MObar,\FF)\to \cdots\to \Tor_{0,n+m}^{\A^*}(H^*\MObar^{\otimes n},\FF) $$

Before showing the general method, let us look at an easy example:

\begin{prop}
	The element $[Sq^i]$ maps to $w_i$ under $\Tor_{1,i}^{\A^*}(\FF,\FF)\to \Tor_{0,i}^{\A^*}(H^*\MObar, \FF)$.
\end{prop}

\begin{proof}
	Recall the definition of the connecting map:
	\[\begin{tikzcd}
		{\Bar_1^{\A^*}(\FF,\FF)} & {\Bar_1^{\A^*}(H^*MO,\FF)} & {\Bar_1^{\A^*}(H^*\MObar,\FF)} \\
		{\Bar_0^{\A^*}(\FF,\FF)} & {\Bar_0^{\A^*}(H^*MO,\FF)} & {\Bar_0^{\A^*}(H^*\MObar,\FF)}
		\arrow[from=1-1, to=2-1]
		\arrow[from=1-2, to=1-1]
		\arrow[from=1-2, to=2-2]
		\arrow[from=1-3, to=1-2]
		\arrow[from=1-3, to=2-3]
		\arrow[from=2-2, to=2-1]
		\arrow[from=2-3, to=2-2]
	\end{tikzcd}\]

	\[\begin{tikzcd}
		{[\Sq^i]} & {[\Sq^i]U} & \\
		& {\Sq^i U} & {w_i\cup U}
		\arrow[maps to, from=1-2, to=1-1]
		\arrow[maps to, from=1-2, to=2-2]
		\arrow[maps to, from=2-3, to=2-2]
	\end{tikzcd}\]
\end{proof}

\begin{cor}[Stong \cite{Stong}, Miller \cite{millernotes}]\label{Cor Hopfinv1}
	Let $M^m$ be a framed manifold, and $N$ be a manifold with boundary $\pa N = M$. Then the element in $\pi_*\S$ is of Hopf invariant one if and only if the relative top Stiefel-Whitney number
	\[ \langle w_{m+1}(\nu_N), [N,M]\rangle \in \FF \]
	is nontrivial.
\end{cor}

We now turn to the general calculations. Before stating the result, we introduce some conventions:

Let $Q$ be a left $\A^*$-module. Then there is a short exact sequence
$$ H^*\MObar \otimes Q \to H^*MO \otimes Q \to Q $$

\begin{defn}
	Let $a$ be an element in $\bar \A^*$, and $q$ be an element in $Q$. Assume $\Delta(a) = \sum a'\otimes a''$. We define the element $\rho_a(q)\in H^*\MObar\otimes Q$ to be
	\[ \rho_a(q) = \sum_{a' \in \bar \A^*} a'U\otimes a''q \]
\end{defn}

Then $a(U\otimes q) = U\otimes aq + \rho_a(q)$.

\begin{prop}
	The composition of the maps below
	$$\Tor_{n,n+m}^{\A^*}(\FF,\FF)\to \Tor_{n-1,n+m}^{\A^*}(H^*\MObar,\FF)\to \cdots\to \Tor_{0,n+m}^{\A^*}(H^*\MObar^{\otimes n},\FF) $$
	sends
	$$\sum [a_1|a_2|\cdots|a_n] \mapsto \sum \rho_{a_1}( \rho_{a_2}( \cdots \rho_{a_{n-1}}( a_n U_n ) \cdots ) ) .$$
\end{prop}

\begin{proof}
	Apply the connecting maps one by one to the element $\sum [a_1|a_2|\cdots|a_n]$. 
	
	Apply the connecting map
	$\Tor_{n,n+m}^{\A^*}(\FF,\FF)\to \Tor_{n-1,n+m}^{\A^*}(H^*\MObar,\FF)$ to the element $\sum [a_1|a_2|\cdots|a_n]$: from the definition, the computations break into 3 steps.
	
	\begin{itemize}
		\item First, take a lift of the element $\sum [a_1|a_2|\cdots|a_n]$ from $\Bar_n(\FF,\FF)$ to $\Bar_n(H^*MO,\FF)$. The lift may be chosen as $\sum [a_1|a_2|\cdots|a_n] U_n$.
		\item Then apply the bar differential to the lift.
		\begin{align*}
			d(\sum [a_1|a_2|\cdots|a_n] U_n) &= \sum [a_1a_2|\cdots|a_n] U_n +\cdots+\sum [a_1|a_2|\cdots |a_{n-2}|a_{n-1}a_n] U_n \\
			&\quad + \sum [a_1|a_2|\cdots|a_{n-1}] a_nU_n \\
			&= \sum [a_1|a_2|\cdots|a_{n-1}] a_nU_n
		\end{align*}
		where the second equality holds because the element $\sum [a_1|a_2|\cdots|a_{n}]$ is a cycle.
		\item Finally, lift the result from $\Bar_{n-1}(H^*MO,\FF)$ to $\Bar_{n-1}(H^*\MObar,\FF)$. This step is automatic, since $H^*\MObar$ is a subgroup of $H^*MO$.
	\end{itemize}
	
	Then apply the map $\Tor_{n-1,n+m}^{\A^*}(H^*\MObar,\FF)\to \Tor_{n-2,n+m}^{\A^*}(H^*\MObar^{\otimes 2},\FF)$ to the element $\sum [a_1|a_2|\cdots|a_{n-1}]a_n U_n$:
	
	\begin{itemize}
		\item Take the lift to be $\sum [a_1|\cdots|a_{n-1}]U_{n-1}\cup a_n U_n$
		\item Apply the bar differential:
		\begin{align*}
			d\left( \sum [a_1|\cdots|a_{n-1}]U_{n-1}\cup a_n U_n \right) &= \sum [a_1a_2|\cdots|a_{n-1}]U_{n-1}\cup a_n U_n +\cdots \\
			&\qquad + \sum [a_1|\cdots|a_{n-2}a_{n-1}]U_{n-1}\cup a_n U_n \\
			&\qquad + \sum [a_1|\cdots|a_{n-2}]a_{n-1}(U_{n-1}\cup a_n U_n) \\
			&= \sum [a_1|\cdots|a_{n-2}]U_{n-1}\cup a_{n-1}(a_n U_n) \\
			&\qquad + \sum [a_1|\cdots|a_{n-2}]a_{n-1}(U_{n-1}\cup a_n U_n)\\
			&= \sum [a_1|\cdots|a_{n-2}] \rho_{a_{n-1}}(a_n U_n) 
		\end{align*}
		\item Then lift the result from $\Bar_{n-2}(H^*MO\otimes \MObar,\FF)$ to $\Bar_{n-2}(H^*\MObar^{\otimes 2},\FF)$, which is automatic.
	\end{itemize}

	The remaining steps are similar to the last step. Repeating the computation yields the final result:
	\[ \sum [a_1|\cdots|a_n] \mapsto \sum \rho_{a_1}( \rho_{a_2}( \cdots \rho_{a_{n-1}}( a_n U_n ) \cdots ) )  \]
	
\end{proof}

The composition $\pi_m \MObar^{\otimes n}\to \Ext_{\A^*}^{0,m}(H^*\MObar^{\otimes n},\FF)\to \FF$ can be interpreted as a characteristic number. The map from $\Ext$ to $\FF$ can be viewed as an element in 
$$\Tor_{0,m}^{A^*}(H^*\MObar^{\otimes n},\FF) = H^*\MObar^{\otimes n}/\bar \A^* (H^*\MObar^{\otimes n})$$
$H^*\MObar = \ker(H^*MO\to H^*\S)$ has a basis $w_I U$, where $w_I$ is a nontrivial product of Stiefel-Whitney classes, and $U$ is the Thom class. Notice that $w_I$ is not allowed to be $1$.

Therefore $H^*\MObar^{\otimes n} = (H^*\MObar)^{\otimes n}$ is generated by elements
$$w_{I_1}U_1 \smile w_{I_2}U_2 \smile \cdots \smile w_{I_n}U_n,$$
where $w_{I_i}$ are nontrivial products of Stiefel-Whitney classes.

Thus the composition map to be analyzed can be rewritten as 
\[ \pi_m \MObar^{\otimes n}\to H_m\MObar^{\otimes n} \to \FF \] 
where the map on the right side is defined as pairing with a certain class in $H^m\MObar^{\otimes n}$.

Using the cobordism-theoretic interpretation, the composition map above,
\[ \pi_m \MObar^{\otimes n}\to H_*\MObar^{\otimes n} \xrightarrow{w_{I_1}U_1 \smile w_{I_2}U_2 \smile \cdots \smile w_{I_n}U_n} \FF \]
can be identified with the characteristic number. More precisely, let $P^m$ be a $\bracket{n}$-manifold with faces $N_1,\dots, N_n$, splitting $\nu_P\cong \nu_1\oplus\cdots\oplus\nu_n$ and trivializations $t_i:\nu_i|_{N_i}\simeq 0$. This corresponds to an element in $\pi_m \MObar^{\otimes n}$.

The trivialization $t_i:\nu_i\simeq 0$ upgrades the characteristic class $w_{I_i}(\nu_i)\in H^*(P,\FF)$ to a class $w_{I_i}(\nu_i, t_i)$ in the relative cohomology group $H^*(P,N_i;\FF)$. Therefore, their product belongs to the top-degree cohomology of $P$ relative to $\pa P$, so we can form the pairing
\[ \langle w_{I_1}(\nu_1, t_1)\smile w_{I_2}(\nu_2, t_2)\cdots \smile w_{I_n}(\nu_n, t_n), [P,\pa P]\rangle \in\FF \]
This characteristic number matches with the image of the element corresponding to $P$ in $\pi_m \MObar^{\otimes n}$ under the composition map. 

Combining all of the above, we get the following theorem:
\begin{thm}[Main Theorem]\label{Thm:Tor-Char}
	Let $P^{n+m}$ be an $(O,\text{fr})^n$-manifold. Let $\sum [a_1|\cdots |a_n] \in \Bar^n(\FF,\FF)$ be a cycle, which corresponds to an element in $\Tor_{n,n+m}^{\A^*}(\FF,\FF)$, thus a map $\Ext^{n,n+m}_{\A^*}(\FF,\FF)\to \FF$. Then, the composition
	\[ \pi_{n+m}\MObar^{\otimes n} \to \Ext_{\A^*}^{0,n+m}(H^*\MObar^{\otimes n}, \FF) \to \Ext^{n,n+m}_{\A^*}(\FF,\FF)\to \FF \]
	sends the $(O,\text{fr})^n$-manifold $P$ to the characteristic number 
    \[ \langle \sum \rho_{a_1}( \rho_{a_2}( \cdots \rho_{a_{n-1}}( a_n U_n ) \cdots ) ), [P,\pa P]\rangle \in \FF .\]
\end{thm}

In the specific case $n=1$, the theorem above is essentially the Corollary~\ref{Cor Hopfinv1}. 

Let $P^{n+m}$ be an $(O,\text{fr})^n$-manifold detected by $p\in \Ext_{\A^*}^{0,n+m}(H^*\MObar^{\otimes n}, \FF)$, and $\tilde p\in \Ext_{\A^*}^{n,n+m}(\FF,\FF)$ be its image under the iterated connecting homomorphisms. By the naturality of the Adams spectral sequence, $\tilde p$ is a permanent cycle, but may be hit by a differential. Its image in the $E_\infty$-page is the associated graded element $[M]$ in Adams filtration $n$, where $M$ is the deepest corner of $P$. Thus, if the element $\tilde p$ is hit by a differential, then the stable homotopy element corresponding to $M$ is of Adams filtration greater than $n$, and need not be zero.

For example, take three $(O,\text{fr})$-manifolds whose framed boundaries represent $2,\sigma,\sigma$ respectively, then the characteristic number corresponding to $h_0 h_3^2$ is nontrivial on their product $(O,\text{fr})^3$, while this element $h_0h_3^2$ is hit by $h_4$ and $2\sigma^2=0$ in $\pi_*\S$.

In the bidegrees of $h_ih_j$ and $h_j^3$ considered below, the Adams $E_2$-group is one-dimensional, and no nonzero Adams differential enters it. Therefore, the corresponding characteristic number is nonzero on the $(O,\text{fr})^n$-manifold if and only if its corner is detected by the corresponding class.

\subsection{Applications}

\subsubsection{On the Adams $2$-line}

In this section, we interpret the elements in the Adams $2$-line. Recall the structure of the Adams $2$-line $\Ext_{\A^*}^{2,*}(\FF,\FF)$: it is generated by the elements 
\[ h_i h_j \in \Ext_{\A^*}^{2,2^i + 2^j}(\FF,\FF), i,j\ge 0, i = j \text{ or } i \le j-2 \]

In the cobar complex $\coBar_{\A^*}^{s,*}(\FF,\FF) = \bar \A_*^{\otimes s}$, explicit representatives of the elements $h_i h_j$ above can be taken as 
\[ [\xi_1^{2^i}|\xi_1^{2^j}] \text{ or } [\xi_1^{2^j}|\xi_1^{2^i}] \in \bar \A_*\otimes \bar \A_* \]

In the filtration $2$ case, the characteristic number $\sum \rho_{a_1}(a_2 U_2)$ in Theorem~\ref{Thm:Tor-Char} admits a clearer interpretation.

\begin{lem}\label{Lem:anti}
	Let $P_1, P_2$ be left $\A^*$-modules. Then $P_1\otimes P_2$ admits a diagonal $\A^*$-action. In $P_1\otimes P_2 / \bar \A^*(P_1\otimes P_2)$, the following relation holds:
	\[ a p_1 \otimes p_2 = p_1 \otimes \chi(a) p_2. \]
\end{lem}

\begin{proof}
	We use induction on $\lvert a\rvert$. When the degree is $0$, the only nontrivial element is $1$, thus the lemma holds trivially. 
	
	Assume the lemma holds for elements in $\A^*$ of degree less than $\lvert a\rvert$, then:
	\begin{align*}
		a(p_1\otimes p_2) &= ap_1\otimes p_2 + p_1\otimes ap_2 + \sum a'p_1\otimes a''p_2 \\
		&= ap_1 \otimes p_2 + p_1\otimes ap_2 + \sum p_1 \otimes \chi(a')a'' p_2 \\
		&= ap_1\otimes p_2 + p_1\otimes (a + \sum \chi(a')a'')p_2 \\
		&= ap_1\otimes p_2 - p_1\otimes \chi(a)p_2
	\end{align*}
	But the LHS belongs to $\bar\A^*(P_1\otimes P_2)$, thus equals 0 in the quotient.
\end{proof}

Let $a\in\A^*$ be an element in the Steenrod algebra, we define the generalized Wu class and Stiefel-Whitney class to be the class satisfying:
\[ \chi(a) U = v_a \cdot U,\quad a U = w_a \cdot U \]

In particular, when $a=\Sq^i$, the corresponding generalized Wu class and Stiefel-Whitney class are simply the ordinary ones, $v_i, w_i$.

\begin{cor}\label{Cor:2linechar}
	Let $P^{m+2}$ be an $(O,\text{fr})^2$ manifold. Let $\sum [a_1|a_2]\in \Bar_{2,m+2}^{A^*}(\FF,\FF)$ be a cycle, which produces a map $\Ext_{\A^*}^{2,m+2}(\FF,\FF)\to \FF$. Then, the composition
	\[ \pi_{m+2}(\MObar^{\otimes 2})\to \Ext^{2,m+2}_{A^*}(\FF,\FF)\to \FF \]
	sends $P$ to the characteristic number 
	\[ \langle \sum v_{a_1}(\nu_1, t_1) \smile w_{a_2}(\nu_2, t_2), [P,\pa P]\rangle \in\FF \]
\end{cor}

\begin{proof}
	Let us analyze the characteristic class $\rho_{a_1}(a_2 U_2)\in \Tor_{0,m+2}(H^*\MObar^{\otimes 2},\FF) = H^{m+2}(\MObar^{\otimes 2}) / \bar A^* H^*(\MObar^{\otimes 2})$.
	
	As computed in Lemma~\ref{Lem:anti}, in $ H^*\MObar^{\otimes 2} / \bar A^* H^*(\MObar^{\otimes 2}) $, the following holds:
	\begin{align*}
		\rho_{a_1}(a_2 U_2) &= a_1 U_1 \smile a_2 U_2 + \sum a_1'U_1\smile a_1'' a_2 U_2 \\
		&= a_1 U_1 \smile a_2 U_2 + \sum \chi(a_1'')a_1'U_1\smile a_2 U_2 \\
		&= (a_1 + \sum  \chi(a_1'')a_1') U_1 \smile a_2 U_2 \\
		&= \chi(a_1) U_1 \smile a_2 U_2
	\end{align*}
\end{proof}

Using this corollary, the Kervaire invariant can be interpreted as a characteristic number. 

\begin{thm}[Kervaire invariant]
	For $n\ge 2$, let $P^{2n}$ be an $(O,\text{fr})^2$-manifold, and $M$ be its corner. Then
	\[ \text{Kervaire}(M) = \langle \sum_{i=0}^{n-1} \binom{n+i}{n} v_{n-i}(\nu_1, t_1)\smile v_{n+i}(\nu_2, t_2), [P,\pa P]\rangle \in \FF \]
\end{thm}

\begin{proof}
	As computed in \cite{giambalvo_miller_2011}, the following relation holds in the Steenrod algebra:
	\[ \sum_{i=0}^{n-1} \binom{n+i}{n} \Sq^{n-i}\chi\Sq^{n+i} = 0 \]
	Therefore the element $\beta_2 := \sum_{i=0}^{n-1} \binom{n+i}{n} [\Sq^{n-i}|\chi\Sq^{n+i}] \in \Bar_{2,2n}^{\A^*}(\FF,\FF)$ is a cycle. Let us analyze the corresponding element in $\Tor_{2,2n}^{\A^*}(\FF,\FF)$. We claim that $\beta_2$ corresponds to $h_j^2$ when $n = 2^j$, and $0$ when $n$ is not of this form.
	
	Assume $j\le k$, $j\neq k-1$. In the cobar complex computing $\Ext_{\A^*}(\FF,\FF)$, the element $h_j h_k$ can be represented by $[\xi_1^{2^k}|\xi_1^{2^j}]$. When $2n = 2^j + 2^k$, it suffices to compute the pairing of these two elements
	\[ \bracket{[\xi_1^{2^k}|\xi_1^{2^j}], \sum_{i=0}^{n-1} \binom{n+i}{n} [\Sq^{n-i}|\chi\Sq^{n+i}]} \]
	When $j\neq k$, on the right-hand side there are no terms in $\bar\A^{2^k}\otimes \bar\A^{2^j}$, so the pairing is $0$. When $j = k$, since $\chi\Sq^{2^j}$ equals $\Sq^{2^j}$ modulo decomposables, the pairing is $\binom{2^j}{2^j} = 1$. This proves the claim above.
	
	Then, applying Corollary~\ref{Cor:2linechar} to the cycle $\beta_2$, we get the desired result.
\end{proof}

Miller proved a similar result in \cite{millernotes}, but some details are implicit. We include a complete proof here:

\begin{thm}[Miller, \cite{millernotes}]
	For $n\ge 2$, let $P^{2n}$ be an $(O,\text{fr})^2$-manifold, and $M$ be its corner. Then
	\[ \text{Kervaire}(M) = \langle \sum_{i=0}^{n-1} v_{n-i}(\nu_1, t_1)\smile v_{i}v_n(\nu_2, t_2), [P,\pa P]\rangle \in\FF \]
\end{thm}

\begin{proof}
	Consider the element 
	\[ \beta_1 := \sum_{i=0}^{n-1} [Sq^{n-i}] v_iv_nU_2 \in \bar \A^*\otimes H^*\MObar \]
	The sum $\sum_{i=0}^n \Sq^{n-i} v_i v_n U_2$ is the degree $2n$ part of $\Sq (v_n \smile \chi \Sq U_2) = \Sq(v_n) \smile U_2$, which equals $\Sq^n(v_n)\smile U_2 = v_n^2\smile U_2$. Hence
	\[ \sum_{i=0}^{n-1} \Sq^{n-i}(v_i v_n U_2) = v_n^2\smile U_2 - \Sq^0(v_n^2 \smile U_2) = 0 \]
	so the element $\beta_1$ is a cycle. 
	
	Due to the structure of $MO$, the cohomology of $MO$ splits as a left $\A^*$-module:
	$$H^*MO = \A^* U \oplus P$$
	where $U$ is the Thom class, and $P$ is a free $\A^*$-module. The exact sequence 
	$$H^*\MObar \to H^*MO\to \FF$$
	becomes
	$$\bar A^*U\oplus P\to \A^*U\oplus P \to \FF$$
	
	Using this splitting, write $v_iv_nU_2 = a_{n+i}U_2 + p_{n+i}$. Since a free $\A^*$-module admits no $\Tor_1$, the element $\beta_1$ is homologous to $\sum_{i=0}^{n-1} [Sq^{n-i}] a_{n+i}U_2$. Then, from the computations of the connecting homomorphism, one sees that $\beta_2' = \sum_{i=0}^{n-1} [Sq^{n-i}|a_{n+i}]$ is mapped to the element in $\Tor$ represented by $\beta_1$.
	
	Now analyze the class represented by $\beta_2'$. Assume $j\le k$ and $j\neq k-1$. In the cobar complex computing $\Ext_{\A^*}(\FF,\FF)$, the element $h_j h_k$ can be represented by $[\xi_1^{2^k}|\xi_1^{2^j}]$. When $2n = 2^j + 2^k$, it suffices to compute the pairing
	\[ \bracket{[\xi_1^{2^k}|\xi_1^{2^j}], \sum_{i=0}^{n-1} [\Sq^{n-i}|a_{n+i}]} .\]
	If $j\neq k$, the right-hand side contains no terms in $\bar\A^{2^k}\otimes \bar\A^{2^j}$, so the pairing is $0$. If $j = k$ (so $n=2^j$), the pairing reduces to
	\[ \bracket{[\xi_1^{2^k}|\xi_1^{2^j}], [\Sq^{2^j}|a_{2^j}]}.\]
	By definition $a_{2^j}=a_n$ satisfies $v_nU_2 = a_{n}U_2 + p_n$, hence $a_n = \chi\Sq^{2^j}$ and $p_n = 0$. Since $\chi\Sq^{2^j}$ equals $\Sq^{2^j}$ modulo decomposables, the pairing is $1$. Therefore $\beta_2'$ corresponds to $h_j^2$ when $n=2^j$, and to $0$ otherwise.
	
	Apply the Theorem~\ref{Thm:Tor-Char} to the cycle $\beta_2'$. This yields:
	\[\begin{tikzcd}[column sep=small]
		{\Tor_{\A^*}^{2,2n}(\FF,\FF)} & {\Tor_{\A^*}^{1,2n}(H^*\MObar,\FF)} & {\Tor_{\A^*}^{0,2n}(H^*\MObar^{\otimes 2},\FF)} \\
		{\beta_2'} & {\beta_1} & {\beta_0 := \sum_{i=0}^{n-1} v_{n-i}(\nu_1)U_1 \smile v_i(\nu_2)v_n(\nu_2)U_2}
		\arrow[from=1-1, to=1-2]
		\arrow[from=1-2, to=1-3]
		\arrow[maps to, from=2-1, to=2-2]
		\arrow[maps to, from=2-2, to=2-3]
	\end{tikzcd}\]
	Therefore, the Kervaire invariant of the corner $M$ is also the characteristic number
	\[ \langle \sum_{i=0}^{n-1} v_{n-i}(\nu_1, t_1)\smile v_{i}v_n(\nu_2, t_2), [P,\pa P]\rangle \in \FF \]
\end{proof}

In \cite{millernotes}, Miller has shown that the characteristic number above can also be identified with the Arf invariant of the canonical quadratic refinement of the product pairing on $H^{n-1}(M,\FF)$, which fits the definition of the Kervaire invariant.

\begin{thm}[Characteristic number for general $h_i h_j$]\label{Thm:hihj}
	Let $P^{2^i + 2^j}$ be an $(O,\text{fr})^2$-manifold, and $M$ be its corner. Then $M$ is detected by $h_i h_j$ (assume $i\le j-2 $) if and only if the following characteristic number is nontrivial:
	\[ \langle v_{2^i}(\nu_1)w_{2^j}(\nu_2) + v_{2^{i+1}}(\nu_1)w_{2^j-2^i}(\nu_2)+\sum_{k=0}^i v_{2^i+2^j-2^k}(\nu_1)w_{2^k}(\nu_2), [P,\pa P]\rangle \in \FF \]
\end{thm}

\begin{proof}
	Consider the following element:
	\[ \beta_2 = [\Sq^{2^i}|\Sq^{2^j}] + [\Sq^{2^{i+1}}|\Sq^{2^j-2^i}]+ \sum_{k=0}^{i} [\Sq^{2^i+2^j-2^k}|\Sq^{2^k}]\in \bar\A^*\otimes \bar\A^* \]
	We have the following two Adem relations:
    \[ \Sq^{2^i}\Sq^{2^j} = \Sq^{2^i+2^j} + \sum_{k=0}^{i-1} \Sq^{2^i+2^j-2^k}\Sq^{2^k} \]
    \[ \Sq^{2^{i+1}}\Sq^{2^j-2^i} = \Sq^{2^i+2^j} + \Sq^{2^j}\Sq^{2^i} \]
	Therefore the element $\beta_2$ is a cycle. Since there is a term $[\Sq^{2^i}|\Sq^{2^j}]$ in this cycle, the corresponding element in $\Tor_{2,2^i+2^j}^{\A^*}(\FF,\FF)$ must be the nontrivial one, dual to $h_ih_j$. 
	
	Applying Corollary~\ref{Cor:2linechar} proves the theorem.
\end{proof}

As shown in \cite{Mahowaldetaj}, the elements $h_1h_j$ survive for all $j\ge 3$. The corresponding characteristic numbers admit a uniform description:

\begin{cor}[Characteristic number for $h_1h_j$]\label{Thm:h1hj}
	Let $P^{2^j + 2}$ be an $(O,\text{fr})^2$-manifold, and $M$ be its corner. Then $M$ is detected by $h_1 h_j$ ($j\ge 3$) if and only if the following characteristic number is nontrivial:
	\[ \langle v_2(\nu_1)w_{2^j}(\nu_2) + v_4(\nu_1)w_{2^j-2}(\nu_2) + v_{2^j+1}(\nu_1)w_1(\nu_2) + v_{2^j}(\nu_1)w_2(\nu_2), [P,\pa P]\rangle  \in\FF \]
\end{cor}

\begin{proof}
	Consider the element $\beta_2\in \Bar_{2,2^j+2}$ defined as:
	\[ \beta_2 = [\Sq^{2}|\Sq^{2^j}] + [\Sq^{4}|\Sq^{2^j-2}] + [\Sq^{2^j+1}|\Sq^{1}] + [\Sq^{2^j}|\Sq^{2}] \]
	An explicit computation using the Adem relation shows that $\beta_2$ is a cycle. Since there is a term $[\Sq^{2}|\Sq^{2^j}]$ in this cycle, the element in $\Tor_{2,2^j+2}^{\A^*}(\FF,\FF)$ represented by $\beta_2$ is dual to $h_1h_j$.
	
	Applying the Corollary~\ref{Cor:2linechar} to the cycle $\beta_2$ shows this corollary.
\end{proof}

Since the classes $h_1h_j$ are shown to survive by a uniform method, one may hope to find a uniform construction for framed manifolds detected by $h_1 h_j$.

\subsubsection{On the Adams $3$-line}

In this section, we construct an explicit cycle in the bar complex that corresponds to the $\Tor$ element dual to $h_j^3$. Using the machinery in Theorem~\ref{Thm:Tor-Char}, it yields a characteristic number for $(O,\text{fr})^3$-manifolds. 

We define $N=2^j$ and $D = 3\cdot 2^j$. For $0\le r<j$, we define the set $B_{r,j}$:
\[ B_{r,j} = \{2^r\}\cup \{ 2^{r+1}\cdot m | 1\le m\le 3\cdot 2^{j-r-1} -2 \} \]
and we define $B_{j,j}$ to be $\{ 2^j \}$.

For $[a|b|c]$ in $\Bar_3$, we define $\cyc [a|b|c]$ to be the cyclic sum $[a|b|c] + [b|c|a] + [c|a|b]$.

\begin{Cons}\label{cons:magic}
	Define the element $\Phi_j$ in $\Bar_{3,3\cdot 2^j}^{\A^*}(\FF,\FF)$ to be 
	\[ \Phi_j := \sum_{r=0}^j \sum_{b\in B_{r,j}} \cyc [2^r|b|D-2^r-b] \]
	in which a number $i$ stands for the element $\Sq^i$.
\end{Cons}

Our next goal is to show that the element $\Phi_j$ is a cycle. If $\Phi_j$ is a cycle, it is straightforward to see that 
\[ \bracket{[\xi_1^{2^j}|\xi_1^{2^j}|\xi_1^{2^j}], \Phi_j} = 1 \]
Therefore the corresponding element in $\Tor$ group is the element dual to $h_j^3$.

Let $R_q$ be the element in $\Bar_2$ so that $\Phi_j = \sum_{q = 0}^D [R_q|\Sq^{D-q}]$, then the cyclic property tells us:
\[ d\Phi_j = \sum_{q=0}^D [dR_q|\Sq^{D-q}] + [\Sq^{D-q}|dR_q] \]

Define the set $E_j$ to be $\{ 0,1,2,2^2,\dots, 2^j, D-2^j, D-2^{j-1},\dots,D-1, D \}$.

\begin{prop}\label{Prop:heavycomputations}
	The differential $dR_q=0$ when $q\in E_j$, and $dR_q = [\Sq^{q}]$ when $q\notin E_j$.
\end{prop}

The proof of this proposition is essentially independent of the rest of the paper, and is therefore postponed to the appendix.

\begin{prop}
	The element $\Phi_j$ is a cycle.
\end{prop}
\begin{proof}
	The cyclic property implies that
	\[ d\Phi_j = \sum_{q=0}^D [dR_q|\Sq^{D-q}] + [\Sq^{D-q}|dR_q] \]
	Apply the proposition above, this differential is $\sum_{q\notin E_j} [\Sq^q|\Sq^{D-q}] + [\Sq^{D-q}|\Sq^q]$. Since the set $E_j$ is symmetric, this sum vanishes, thus $\Phi_j$ is a cycle.
\end{proof}

Thus $h_j^3$ can be translated into a characteristic number:

\begin{thm}[Characteristic number for $h_j^3$]\label{Thm:hj3}
	Let $P^{3\cdot 2^j}$ be an $(O,\text{fr})^3$-manifold, and $M$ be its corner, which is a framed manifold of dimension $3\cdot 2^j - 3$. Then $M$ is detected by $h_j^3$ if and only if the following characteristic number is nontrivial:
	\[ \langle \sum_{(d,e,f)} \sum_{i=1}^e \sum_{k=0}^{e-i} \sum_{s=0}^k \binom{f-k+s-1}{s} v_d(\nu_1)w_i(\nu_2)w_{k-s}(\nu_3)w_{f+s}(\nu_3)w_{e-i-k}(\nu_3), [P,\pa P]\rangle \]
	where the outer sum ranges over all cyclic permutations $(d,e,f)$ of $$(2^r,b,D-2^r-b),$$
	with $0\le r\le j$, $b\in B_{r,j}$.
\end{thm}

\begin{proof}
	Apply the Theorem~\ref{Thm:Tor-Char} to the cycle $\Phi_j$, $M$ is detected by $h_j^3$ if and only if the characteristic number $\sum_{(d,e,f)} \rho_{\Sq^d}(\rho_{\Sq^e}(\Sq^f U_3))$ is nontrivial. 
	
	The rest of the proof is devoted to showing that the two characteristic numbers above are homologous. As computed in Lemma~\ref{Lem:anti},
	\[ \rho_{\Sq^d}(\rho_{\Sq^e}(\Sq^f U_3)) = \chi\Sq^d U_1 \smile \rho_{\Sq^e}(w_f(\nu_3)\smile U_3) \text{ in } \Tor_{0,3\cdot 2^j}(H^*\MObar^{\otimes 3},\FF) \]
	
	And the term
	\[ \chi\Sq^d U_1 \smile \rho_{\Sq^e}(w_f(\nu_3)\smile U_3) = \sum_{i=1}^e v_d(\nu_1) U_1 \smile \Sq^{i}U_2 \smile \Sq^{e-i}(w_f(\nu_3)\smile U_3) \]
	\[ = \sum_{i=1}^e \sum_{k=0}^{e-i} v_d(\nu_1) U_1 \smile \Sq^{i}U_2 \smile (\Sq^{k}(w_f(\nu_3))\smile \Sq^{e-i-k}U_3) \]
	\[ = \sum_{i=1}^e \sum_{k=0}^{e-i} \sum_{s=0}^k \binom{f-k+s-1}{s} v_d(\nu_1) U_1 \smile \Sq^{i}U_2 \smile (w_{k-s}(\nu_3)(w_{f+s}(\nu_3)w_{e-i-k}(\nu_3)U_3) \]
	

\end{proof}
The element $h_j^3$ supports a nontrivial $d_4$-differential for $j\ge 5$, $d_4(h_j^3) = h_0^3 g_{j-2}\neq 0$, as shown in \cite{IWX} for the $j=5$ case and \cite{BXhj3} for the $j\ge 6$ case. Therefore the characteristic number above cannot be nontrivial when $j\ge 5$.

\appendix

\section{A Technical Proof}
\label{sec:computation}
The proof of Proposition~\ref{Prop:heavycomputations} was postponed until later. Here is the complete proof:

\begin{proof}
	Let $r = 0,1,\dots,j$ and $b\in B_{r,j}$. Then the term $\cyc[2^r|b|D-2^r-b]$ may contribute to $R_q$ in three ways:
	\begin{itemize}
		\item Type A (from $[2^r | b | D-2^r-b]$): The third coordinate is $D-2^r-b = D-q$, which forces $b = q-2^r$. This provides the pair $(2^r, q-2^r)$, existing if and only if $q-2^r \in B_{r,j}$.
		\item Type B (from $[b | D-2^r-b | 2^r]$): The third coordinate is $2^r = D-q$. This forces $q = D-2^r$. The pair is $(b, q-b)$, existing for all $b \in B_{r,j}$.
		\item Type C (from $[D-2^r-b | 2^r | b]$): The third coordinate is $b = D-q$. This provides the pair $(q-2^r, 2^r)$, existing if and only if $D-q \in B_{r,j}$.
	\end{itemize}

	First consider the case $q\notin E_j$: in this case, Type B condition $q = D-2^r$ never holds, so only Type A and C need to be considered. 
	
	The Type A condition is $2^r + b = q$. Since $q$ is not a power of $2$, the only possibility is that $r = v_2(q)$, and $b = q-2^r$ is a multiple of $2^{r+1}$. Since $q$ is not of the form $D-2^i$, this $b$ cannot be greater than $2^{r+1}(3\cdot 2^{j-r-1}-2)$. Hence this term is valid. The contribution of the Type A elements is
	\[ [2^{v_2(q)}|q-2^{v_2(q)}]. \]
	
	The Type C condition is $b = D-q$. Since $D-q$ cannot be a power of $2$, $b$ cannot be $2^r$, thus $2^{r+1}|b$. Therefore $r$ should satisfy $0\le r < v_2(q)$. In each case, $b = D-q$ is valid. Thus the contribution of the Type C elements is
	\[ \sum_{i = 0}^{v_2(q)-1} [q-2^i|2^i] \]
	
	Thus in this case $dR_q$ equals $\Sq^{2^{v_2(q)}}\Sq^{q-2^{v_2(q)}} + \sum_{i=0}^{v_2(q)-1} \Sq^{q-2^i}\Sq^{2^i}$. As the Adem relation shows,
	\[ \Sq^{2^{v_2(q)}}\Sq^{q-2^{v_2(q)}} = \sum_{k=0}^{\lfloor 2^{v_{2}(q)}/2 \rfloor} \binom{q-2^{v_2(q)} - k - 1}{2^{v_2(q)} - 2k} \Sq^{q-k} \Sq^k \]
	A careful analysis using the Lucas theorem shows that the binomial coefficient above is nontrivial only for $k=0$ or $k = 2^i$ with $0\le i< v_2(q)$. Therefore the only remaining term is $\Sq^q\Sq^0 = \Sq^q$, so 
	\[ dR_q = [\Sq^q] \text{ , for } q \notin E_j. \]

	Now consider the case $q\in E_j$. The special case $q=0,1,D$ is trivial, since there are no such terms in the sum. When $q=2^s, 1\le s \le j+1$, the analysis is similar: The Type B condition $q=D-2^r$ holds only for $q=2N$, in which case it contributes $[N|N]$; otherwise Type B elements contribute nothing.
	
	The Type A condition is $2^r+b=q$, so $r$ must be $s-1$, and $b = 2^r$. Thus the Type A element contributes $[q/2|q/2]$. The Type C condition is $D-b = 2^s$, so $r$ should be $0,1,\dots,s-1$. When $s\neq j+1$, the case $s-1$ is invalid because $b=D-2^s> 2^{r+1}(3\cdot 2^{j-r-1}-2)$. When $s = j+1$, this case is valid, since $b=2^r=N$. Thus the contribution of Type C elements is $\sum_{i=0}^{s-2}[q-2^i|2^i](+[N|N],\text{ for }s=j+1)$. Thus
	\[ dR_q = \Sq^{q/2}\Sq^{q/2} + \sum_{i=0}^{s-2} \Sq^{q-2^i}\Sq^{2^i} \]
	
	As the Adem relation and Lucas theorem show, the product above is trivial.

		Finally, consider the case $q = D-2^u, 0\le u<j$. In this case, the Type A condition is $2^r + b = D-2^u$. This implies $r=u$, thus $b = D-2^{r+1}$ is beyond the range. Hence Type A elements contribute nothing. 
	
	The Type B condition is $2^r = 2^u$, so $r = u$, and $b$ can be any element in $B_{u,j}$. Thus the contribution is 
	\[ \sum_{b\in B_{u,j}} [b|q-b] \]
	
	The Type C condition is $b = 2^u$, so $r$ could be $0,1,\dots,u$. The contribution is 
	\[ \sum_{i = 0}^{u} [q-2^i|2^i] \]
	
	Thus the total differential is:
	\[ dR_q = \sum_{b\in B_{u,j}} \Sq^{b}\Sq^{q-b} + \sum_{i = 0}^{u} \Sq^{q-2^i}\Sq^{2^i} \]
	
	From now on our proof is devoted to the computation of $dR_q$, which should be $0$.
	
	Introduce the following notation:
	\[ x=2^u, M=2^{j-u} \]
	and $q = 3\cdot 2^j - 2^u = x(3M-1)$.
	
	The sum $\sum_{b\in B_{u,j}} \Sq^{b}\Sq^{q-b}$ should be split into $3$ parts: 
	\begin{itemize}
		\item $\Sq^{x}\Sq^{q-x}$
		\item $\Sq^{2xm}\Sq^{q-2xm}, 1\le m\le M-1$
		\item $\Sq^{2xm}\Sq^{q-2xm}, M\le m\le 3M/2 - 2$
	\end{itemize}
	The last part is already in admissible form, so only the first two parts need to be expanded.
	
	As computed above, the first term equals
	\[ \Sq^{x}\Sq^{q-x} = \Sq^{q} + \sum_{i=0}^{u-1} \Sq^{q-2^i}\Sq^{2^i} \]
	
	Now compute the second term $E = \sum_{m=1}^{M-1} \Sq^{2xm}\Sq^{q-2xm}$. The coefficient of admissible term $\Sq^{q-t}\Sq^t$ is 
	\[ e(t) := \sum_{m=1, 2xm\ge 2t}^{M-1} \binom{x(3M-1-2m)-t-1}{2xm-2t} \]
	
	Assume $t = px + r, 0\le r < x, 0\le p<M$. In the case $r=0$,
	\[ \sum_{m=1,2m\ge 2p}^{M-1} \binom{3M-2-2m-p}{2m-2p} \equiv \delta_{p,0}+\sum_{n\ge 0}\binom{3M-3p-2n-2}{2n} = \delta_{p,0}+H(3M-3p-2) \]
	where $H$ is the function $H(A) = \sum_{n\ge 0}\binom{A-2n}{2n}$.
	
	The generating function of $H$ is
	\begin{align*}
		\sum_{A\ge 0}H(A)z^A &= \sum_{n\ge 0}\sum_{A\ge 0} \binom{A-2n}{2n}z^A \\
		&= \sum_{n\ge 0}\sum_{B\ge 0}\binom{B}{2n} z^{B+2n}\\
		&= \sum_{n\ge 0}z^{2n}\sum_{B\ge 0}\binom{B}{2n}z^B\\
		&= \sum_{n\ge 0}z^{2n}\frac{z^{2n}}{(1-z)^{2n+1}}\\
		&\equiv \sum_{n\ge 0}\frac{1}{1+z} \left( \frac{z^2}{1+z} \right)^{2n}\\
		&= \frac{1}{1+z} \cdot \frac{1}{1+\left( \frac{z^2}{1+z} \right)^2}\\
		&\equiv \frac{1+z}{1+z^2+z^4} = \frac{1+z+z^2+z^3}{1+z^6} 
	\end{align*}
	
	Thus $H(A)\equiv 1$ when $A\equiv 0,1,2,3 \mod 6$ and $H(A)\equiv 0$ otherwise. Therefore $e(px)=1$ for $p=0$ or $p$ is odd, and trivial otherwise.
	
	In the case $0<r<x$, by Lucas' theorem, the number $\binom{x(3M-1-2m-p)-r-1}{2xm-2px-2r}$ is nontrivial only when $\binom{x-r-1}{-2r \mod x}$ is nontrivial. As analyzed above, this happens only when $r = 2^v$, for some $0\le v < u$. In this case,
	\[ \binom{x(3M-1-2m-p)-r-1}{2xm-2px-2r} = \binom{3M-2m-p-2}{2m-2p-1} \]
	\[ e(px+r) = \sum_{m=1,2m-2p-1\ge 0}^{M-1} \binom{3M-2m-p-2}{2m-2p-1} = \sum_{n\ge 0}^{+\infty}\binom{3M-3p-2n-4}{2n+1} = J(3M-3p-4) \]
	where in the second equation we set $n = m - p - 1$, and the function $J$ is defined as $J(A) = \sum_{n\ge 0}\binom{A-2n}{2n+1}$.
	
	The generating function of $J$ is 
	\begin{align*}
		\sum_{A\ge 0} J(A)z^A &= \sum_{n\ge 0}\sum_{A\ge 0} \binom{A-2n}{2n+1} z^A \\
		&= \sum_{n\ge 0}\sum_{B\ge 0}\binom{B}{2n+1}z^{B+2n} \\
		&= \sum_{n\ge 0} z^{2n} \sum_{B\ge 0}\binom{B}{2n+1}z^{B} \\
		&= \sum_{n\ge 0} z^{2n} \frac{z^{2n+1}}{(1-z)^{2n+2}} \\
		&= \sum_{n\ge 0} \frac{z}{(1-z)^2} \left( \frac{z^2}{1-z} \right)^{2n} \\
		&\equiv \frac{z}{(1-z)^2}\cdot \frac{1}{1+\frac{z^4}{(1+z)^{2}}} \\
		&\equiv \frac{z}{1+z^2+z^4} = \frac{z+z^3}{1+z^6}
	\end{align*}
	Thus $J(A)\equiv 1$ when $A\equiv 1,3 \mod 6$, and $J(A)\equiv 0$ otherwise. Hence $e(px+r)\equiv 0$ always holds.
	
	Therefore, the result is:
	\[ \sum_{m=1}^{M-1} \Sq^{2xm}\Sq^{q-2xm} = \Sq^{q} + \sum_{s=0}^{M/2-1} \Sq^{q-(2s+1)x}\Sq^{(2s+1)x} \]
	
	Therefore, the total sum is
	\begin{align*}
		\sum_{b\in B_{u,j}} \Sq^b \Sq^{q-b} &= \Sq^x\Sq^{q-x} + \sum_{m=1}^{M-1} \Sq^{2xm} \Sq^{q-2xm} + \sum_{m=M}^{3M/2 - 2} \Sq^{2xm}\Sq^{q-2xm} \\
		&= \Sq^q + \sum_{i=0}^{u-1}\Sq^{q-2^i}\Sq^{2^i} \\
		&+ \Sq^{q} + \sum_{s=0}^{M/2-1} \Sq^{q-(2s+1)x}\Sq^{(2s+1)x} \\
		&+ \sum_{m=M}^{3M/2 - 2} \Sq^{2xm} \Sq^{q-2xm} \\
		&= \sum_{i=0}^{u-1} \Sq^{q-2^i} \Sq^{2^i} + \Sq^{q-x}\Sq^x = \sum_{i=0}^u \Sq^{q-2^i}\Sq^{2^i}
	\end{align*}
	Therefore, $\sum_{b\in B_{u,j}} \Sq^{b}\Sq^{q-b} = \sum_{i = 0}^{u} \Sq^{q-2^i}\Sq^{2^i}$, so $dR_q = 0$.	
\end{proof}

\bibliographystyle{alpha}
\bibliography{bibliography}

@article{Laures2000ONCO,
  title={On Cobordism of Manifolds with Corners},
  author={Gerd Laures},
  journal={Transactions of the American Mathematical Society},
  year={2000},
  volume={352},
  pages={5667-5688},
  url={https://api.semanticscholar.org/CorpusID:9753923}
}

@inbook{Stong,
 ISBN = {9780691080642},
 URL = {http://www.jstor.org/stable/j.ctt183pnqj.9},
 author = {Robert E. Stong},
 booktitle = {Notes on Cobordism Theory},
 pages = {90--109},
 publisher = {Princeton University Press},
 title = {Unoriented Cobordism},
 urldate = {2026-05-17},
 year = {1968}
}

@article{bruner2001extended,
  title={Extended powers of manifolds and the Adams spectral sequence},
  author={Bruner, Robert R},
  year={2001}
}

@article{Wood,
    author  = {Wood, R. M. W.},
    title   = {Framing the exceptional {Lie} group {$G_2$}},
    journal = {Topology},
    volume  = {15},
    number  = {4},
    pages   = {303--320},
    year    = {1976},
    doi     = {10.1016/0040-9383(76)90023-9}
}

@article{OSSA1982315,
title = {Lie groups as framed manifolds},
journal = {Topology},
volume = {21},
number = {3},
pages = {315-323},
year = {1982},
issn = {0040-9383},
doi = {https://doi.org/10.1016/0040-9383(82)90013-1},
url = {https://www.sciencedirect.com/science/article/pii/0040938382900131},
author = {Erich Ossa}
}

@article{minami2025homotopy,
  title={On homotopy elements represented by quotients of Lie groups},
  author={Minami, Haruo},
  journal={arXiv preprint arXiv:2511.16121},
  year={2025}
}

@article{BXhj3,
    author  = {Burklund, Robert and Xu, Zhouli},
    title   = {The {Adams} differentials on the classes {$h_j^3$}},
    journal = {Invent. Math.},
    volume  = {239},
    number  = {1},
    pages   = {1--77},
    year    = {2025},
    doi     = {10.1007/s00222-024-01298-6}
}

@article {AdamsSseq,
    AUTHOR = {Adams, J. F.},
     TITLE = {On the structure and applications of the {S}teenrod algebra},
   JOURNAL = {Comment. Math. Helv.},
  FJOURNAL = {Commentarii Mathematici Helvetici},
    VOLUME = {32},
      YEAR = {1958},
     PAGES = {180--214},
      ISSN = {0010-2571},
   MRCLASS = {55.00},
  MRNUMBER = {96219},
MRREVIEWER = {Franklin P. Peterson},
       DOI = {10.1007/BF02564578},
       URL = {https://doi.org/10.1007/BF02564578},
}

@article {Adams,
    AUTHOR = {Adams, J. F.},
     TITLE = {On the non-existence of elements of {H}opf invariant one},
   JOURNAL = {Ann. of Math. (2)},
  FJOURNAL = {Annals of Mathematics. Second Series},
    VOLUME = {72},
      YEAR = {1960},
     PAGES = {20--104},
      ISSN = {0003-486X},
   MRCLASS = {55.40},
  MRNUMBER = {141119},
MRREVIEWER = {M. A. Kervaire},
       DOI = {10.2307/1970147},
       URL = {https://doi.org/10.2307/1970147},
}

@misc{LWXKerv,
      title={On the Last Kervaire Invariant Problem}, 
      author={Weinan Lin and Guozhen Wang and Zhouli Xu},
      year={2025},
      eprint={2412.10879},
      archivePrefix={arXiv},
      primaryClass={math.AT},
      url={https://arxiv.org/abs/2412.10879}, 
}

@article{Browder1969Kervaire,
 ISSN = {0003486X, 19398980},
 URL = {http://www.jstor.org/stable/1970686},
 author = {William Browder},
 journal = {Annals of Mathematics},
 number = {1},
 pages = {157--186},
 publisher = {[Annals of Mathematics, Trustees of Princeton University on Behalf of the Annals of Mathematics, Mathematics Department, Princeton University]},
 title = {The Kervaire Invariant of Framed Manifolds and its Generalization},
 urldate = {2026-05-29},
 volume = {90},
 year = {1969}
}

@unpublished{millernotes,
  title={Browder's theorem and manifolds with corners},
  author={Miller, Haynes R. and Jean Lannes},
  year={2009},
  month={June},
  note={Lecture notes, Massachusetts Institute of Technology},
  url={https://math.mit.edu/~hrm/papers/kervaire-corners.pdf}
}

@mastersthesis{Ozornova09,
  author = {Ozornova, Viktoriya},
  title  = {Eine geometrische Beschreibung der {Thom}-Reduktion},
  school = {Ruhr-Universit{\"a}t Bochum},
  year   = {2009},
  type   = {Diplomarbeit}
}

@article{giambalvo_miller_2011,
    author  = {Giambalvo, Vince and Miller, Haynes R.},
    title   = {More on the anti-automorphism of the {Steenrod} algebra},
    journal = {Algebr. Geom. Topol.},
    volume  = {11},
    number  = {5},
    pages   = {2579--2585},
    year    = {2011},
    doi     = {10.2140/agt.2011.11.2579}
}

@article{Jones30,
title = {The Kervaire invariant of extended power manifolds},
journal = {Topology},
volume = {17},
number = {3},
pages = {249-266},
year = {1978},
issn = {0040-9383},
doi = {https://doi.org/10.1016/0040-9383(78)90029-0},
url = {https://www.sciencedirect.com/science/article/pii/0040938378900290},
author = {John D.S. Jones}
}

@article{pontryagin1976smooth,
    author  = {Pontryagin, L. S.},
    title   = {Smooth manifolds and their applications in homotopy theory},
    journal = {Amer. Math. Soc. Transl. (2)},
    volume  = {11},
    pages   = {1--114},
    year    = {1959}
}

@article{thom1954quelques,
  title={Quelques propri{\'e}t{\'e}s globales des vari{\'e}t{\'e}s diff{\'e}rentiables},
  author={Thom, Ren{\'e}},
  journal={Commentarii Mathematici Helvetici},
  volume={28},
  number={1},
  pages={17--86},
  year={1954},
  publisher={Springer}
}

@article {LinExt4,
    AUTHOR = {Lin, Wen-Hsiung},
     TITLE = {{${\rm Ext}^{4,\ast}_A(\Bbb Z/2,\Bbb Z/2)$} and {${\rm
              Ext}^{5,\ast}_A(\Bbb Z/2,\Bbb Z/2)$}},
   JOURNAL = {Topology Appl.},
  FJOURNAL = {Topology and its Applications},
    VOLUME = {155},
      YEAR = {2008},
    NUMBER = {5},
     PAGES = {459--496},
      ISSN = {0166-8641,1879-3207},
   MRCLASS = {55S10 (55T15)},
  MRNUMBER = {2380930},
MRREVIEWER = {Donald\ M.\ Davis},
       DOI = {10.1016/j.topol.2007.11.003},
       URL = {https://doi.org/10.1016/j.topol.2007.11.003},
}

@book{adams1974stable,
  title={Stable Homotopy and Generalised Homology},
  author={Adams, J. F.},
  year={1974},
  publisher={University of Chicago Press},
  series={Chicago Lectures in Mathematics},
  address={Chicago, IL}
}

@article {Maythesis,
    AUTHOR = {May, J. P.},
     TITLE = {The cohomology of restricted {L}ie algebras and of {H}opf
              algebras},
   JOURNAL = {J. Algebra},
  FJOURNAL = {Journal of Algebra},
    VOLUME = {3},
      YEAR = {1966},
     PAGES = {123--146},
      ISSN = {0021-8693},
   MRCLASS = {18.20 (17.30)},
  MRNUMBER = {193126},
MRREVIEWER = {J.\ F.\ Adams},
       DOI = {10.1016/0021-8693(66)90009-3},
       URL = {https://doi.org/10.1016/0021-8693(66)90009-3},
}

@article {MahowaldTangora,
    AUTHOR = {Mahowald, Mark and Tangora, Martin},
     TITLE = {Some differentials in the {A}dams spectral sequence},
   JOURNAL = {Topology},
  FJOURNAL = {Topology. An International Journal of Mathematics},
    VOLUME = {6},
      YEAR = {1967},
     PAGES = {349--369},
      ISSN = {0040-9383},
   MRCLASS = {55.52},
  MRNUMBER = {214072},
MRREVIEWER = {J.\ F.\ Adams},
       DOI = {10.1016/0040-9383(67)90023-7},
       URL = {https://doi.org/10.1016/0040-9383(67)90023-7},
}

@article {IWX,
    AUTHOR = {Isaksen, Daniel C. and Wang, Guozhen and Xu, Zhouli},
     TITLE = {Stable homotopy groups of spheres: from dimension 0 to 90},
   JOURNAL = {Publ. Math. Inst. Hautes \'Etudes Sci.},
  FJOURNAL = {Publications Math\'ematiques. Institut de Hautes \'Etudes
              Scientifiques},
    VOLUME = {137},
      YEAR = {2023},
     PAGES = {107--243},
      ISSN = {0073-8301,1618-1913},
   MRCLASS = {55T15 (14F42)},
  MRNUMBER = {4588596},
       DOI = {10.1007/s10240-023-00139-1},
       URL = {https://doi.org/10.1007/s10240-023-00139-1},
}

@article{Mahowaldetaj,
    author  = {Mahowald, Mark},
    title   = {A new infinite family in {${}_2\pi_*^s$}},
    journal = {Topology},
    volume  = {16},
    number  = {3},
    pages   = {249--256},
    year    = {1977},
    doi     = {10.1016/0040-9383(77)90005-2}
}

@article {BJMtheta5,
    AUTHOR = {Barratt, M. G. and Jones, J. D. S. and Mahowald, M. E.},
     TITLE = {Relations amongst {T}oda brackets and the {K}ervaire invariant
              in dimension {$62$}},
   JOURNAL = {J. London Math. Soc. (2)},
  FJOURNAL = {Journal of the London Mathematical Society. Second Series},
    VOLUME = {30},
      YEAR = {1984},
    NUMBER = {3},
     PAGES = {533--550},
      ISSN = {0024-6107,1469-7750},
   MRCLASS = {55Q45 (55T15)},
  MRNUMBER = {810962},
MRREVIEWER = {Haynes\ R.\ Miller},
       DOI = {10.1112/jlms/s2-30.3.533},
       URL = {https://doi.org/10.1112/jlms/s2-30.3.533},
}

@article {Xu,
    AUTHOR = {Xu, Zhouli},
     TITLE = {The strong {K}ervaire invariant problem in dimension 62},
   JOURNAL = {Geom. Topol.},
  FJOURNAL = {Geometry \& Topology},
    VOLUME = {20},
      YEAR = {2016},
    NUMBER = {3},
     PAGES = {1611--1624},
      ISSN = {1465-3060,1364-0380},
   MRCLASS = {55Q45},
  MRNUMBER = {3523064},
MRREVIEWER = {Katsumi\ Shimomura},
       DOI = {10.2140/gt.2016.20.1611},
       URL = {https://doi.org/10.2140/gt.2016.20.1611},
}

@article {HHR,
    AUTHOR = {Hill, M. A. and Hopkins, M. J. and Ravenel, D. C.},
     TITLE = {On the nonexistence of elements of {K}ervaire invariant one},
   JOURNAL = {Ann. of Math. (2)},
  FJOURNAL = {Annals of Mathematics. Second Series},
    VOLUME = {184},
      YEAR = {2016},
    NUMBER = {1},
     PAGES = {1--262},
      ISSN = {0003-486X,1939-8980},
   MRCLASS = {55P91 (55N22 55P42 55Q45 55T15 55U35 57R15)},
  MRNUMBER = {3505179},
MRREVIEWER = {Paul\ G.\ Goerss},
       DOI = {10.4007/annals.2016.184.1.1},
       URL = {https://doi.org/10.4007/annals.2016.184.1.1},
}

@book{steenrod1962cohomology,
  title={Cohomology operations},
  author={Steenrod, Norman Earl},
  number={50},
  year={1962},
  publisher={Princeton University Press}
}

@article{adem1952iteration,
  title={The iteration of the Steenrod squares in algebraic topology},
  author={Adem, Jos{\'e}},
  journal={Proceedings of the National Academy of Sciences},
  volume={38},
  number={8},
  pages={720--726},
  year={1952}
}

@article{milnor1958steenrod,
  title={The Steenrod algebra and its dual},
  author={Milnor, John},
  journal={Annals of Mathematics},
  volume={67},
  number={1},
  pages={150--171},
  year={1958},
  publisher={JSTOR}
}

\end{document}